\documentclass[11pt,a4paper]{article}
\usepackage[T1]{fontenc}
\usepackage[utf8]{inputenc}
\usepackage{lmodern}
\usepackage[a4paper,margin=25mm]{geometry}
\usepackage{amsmath,amssymb,amsthm,mathtools}
\usepackage{microtype}
\usepackage{enumitem}
\usepackage{xcolor}
\usepackage{pgfplots}
\pgfplotsset{compat=1.12}
\usepackage[hidelinks]{hyperref}
\hypersetup{
  pdftitle={Large deviations for the hierarchical Lorentz mirror model},
  pdfauthor={Rapha\"el Lefevere and Ignacio Madrid}}
\numberwithin{equation}{section}
\newtheorem{theorem}{Theorem}[section]
\newtheorem{lemma}[theorem]{Lemma}
\newtheorem{proposition}[theorem]{Proposition}
\newtheorem{corollary}[theorem]{Corollary}
\theoremstyle{definition}
\newtheorem{definition}[theorem]{Definition}
\theoremstyle{remark}
\newtheorem{remark}[theorem]{Remark}
\newtheorem*{remark*}{Remark}
\newcommand{\E}{\mathbb E}
\newcommand{\Pp}{\mathbb P}
\newcommand{\Var}{\operatorname{Var}}
\newcommand{\Cov}{\operatorname{Cov}}
\newcommand{\arcosh}{\operatorname{arcosh}}
\newcommand{\KL}{\mathcal J}
\newcommand{\Tin}[1]{T^{\circ #1}}
\newcommand{\cothh}{\operatorname{coth}}
\newcommand{\st}{\preceq_{\mathrm{st}}}
\newcommand{\law}{\overset{\mathrm d}{=}}
\title{Large deviations for the hierarchical Lorentz mirror model}
\author{Rapha\"el Lefevere\thanks{Laboratoire de Probabilit\'es,
Statistique et Mod\'elisation (LPSM), Universit\'e Paris Cit\'e,
CNRS, Paris, France; and French-Japanese Laboratory of Mathematics
and its Interactions (FJ-LMI), IRL 2025, CNRS--The University of Tokyo,
Tokyo, Japan. Email: \href{mailto:lefevere@lpsm.paris}{\texttt{lefevere@lpsm.paris}}.}
\and Ignacio Madrid\thanks{Institute of Industrial Science,
The University of Tokyo, Tokyo, Japan.
Email: \href{mailto:madrid@sat.t.u-tokyo.ac.jp}{\texttt{madrid@sat.t.u-tokyo.ac.jp}}.}}
\date{\today}
\begin{document}
\maketitle
\vspace{-1.5em}
\begin{abstract}
We study the hierarchical Lorentz mirror model introduced by Lefevere and
Tasaki. At each generation, independent crossing counts are summed to
form the sizes of two pools of endpoints. A uniform matching pairs all endpoints,
and the pairs joining opposite sides give the next crossing count.
Write $C_n$ for the count at generation $n$.
For $d\ge3$ and $q=2^{d-2}$, the mean recursion of Lefevere and
Tasaki implies that $\E C_n/q^n$ has a limit $\lambda$. We sharpen
their lower bound on $\lambda$ to cover every positive even initial
count and determine the limiting scaled cumulant generating function
for every real field. We obtain a full
large-deviation principle with an explicit strongly convex rate function,
the exponential decay rate of the probability of no crossings, and
quantitative convergence estimates for the scaled cumulant generating
function and its convex conjugate. A separate moment argument proves
the $2/3$ variance-to-mean law predicted by Lefevere and Tasaki and
gives the first correction to the mean. A size-biased coupling
gives exponential-moment bounds, which we propagate through
the matching recursion by conditioning on endpoint colors and controlling
the contribution of unequal pools.
\end{abstract}
\par\normalsize

\section{Introduction}\label{sec:introduction}
The lattice Lorentz mirrors model~\cite{RC1988} asks how macroscopic
transport can emerge from deterministic motion in a random, fixed environment. Local
pairings route particles without stochastic forcing; trajectories
joining opposite boundaries carry the stationary current.
Chiffaudel and Lefevere~\cite{CL2016} formulate the connection between
Fick's law and the statistics of these crossing trajectories.
The crossing count is thus a geometric conductance observable,
and its fluctuations describe variation between environments.
Normal conductance scaling predicts a mean proportional to the
cross-section divided by the length, but does not by itself
determine the fluctuations or their large deviations.
Rigorous results for related lattice models include a lower bound on
escape probabilities in two dimensions~\cite{KS2015}, Fick's law for
a random lattice Lorentz gas~\cite{Lefevere2015}, and diffusive motion
at low mirror density in dimensions at least four, up to polynomial
time scales in the inverse density~\cite{EGH2025}.

The hierarchical model of Lefevere and Tasaki~\cite{LT20C} replaces
the lattice geometry by a recursion for crossing counts. Independent
smaller blocks are pooled in parallel on each
side, and their interface channels are joined by a uniform
matching. This gives an exact recursion for the full crossing-count
distribution. It is an idealized coarse-graining of the original
Lorentz mirrors model: independence and uniform interface matching are part of its
definition, rather than consequences proved for the original
lattice environment. The related slab-composition approach to the
original model in~\cite{Lefevere2025} uses a closure assumption on
trajectory correlations. The hierarchy makes it possible to study
the consequences of matching without such a closure in the
distributional recursion.

Let $C_n$ be the crossing count, $\mu_n=\E C_n$, $v_n=\Var C_n$,
and $q=2^{d-2}>1$. Lefevere and Tasaki proved normal-conductance
bounds of order $q^n$ whenever the even initial count $A_0$ satisfies
$A_0\ge q$~\cite[End Matter, Theorems~1 and~3]{LT20C}. In $d=3$ this
includes every positive even $A_0$. Their upper recursion also implies
that $\mu_n/q^n$ has a limit $\lambda$. In Section~\ref{sec:mean} we
use their reciprocal-moment estimate to sharpen the lower bound to
$\lambda>A_0-1/[4(q-1)]$. Thus $\lambda$ is positive also for
$2\le A_0<q$ in higher dimensions.

For the fluctuations, Lefevere and Tasaki predicted $v_n/\mu_n\to2/3$
by a Gaussian closure of the matching recursion~\cite[Eqs.~(8)--(9)]{LT20C}.
We prove this prediction by bounding the error in their variance
recursion. The same moment estimates give the finite correction
$\mu_n-\lambda q^n\to-1/[12(q-1)]$. Our main result determines the
limiting scaled cumulant generating function (SCGF) for every real
field. We also obtain the large-deviation principle and the exponential
decay rate of the probability of no crossings.

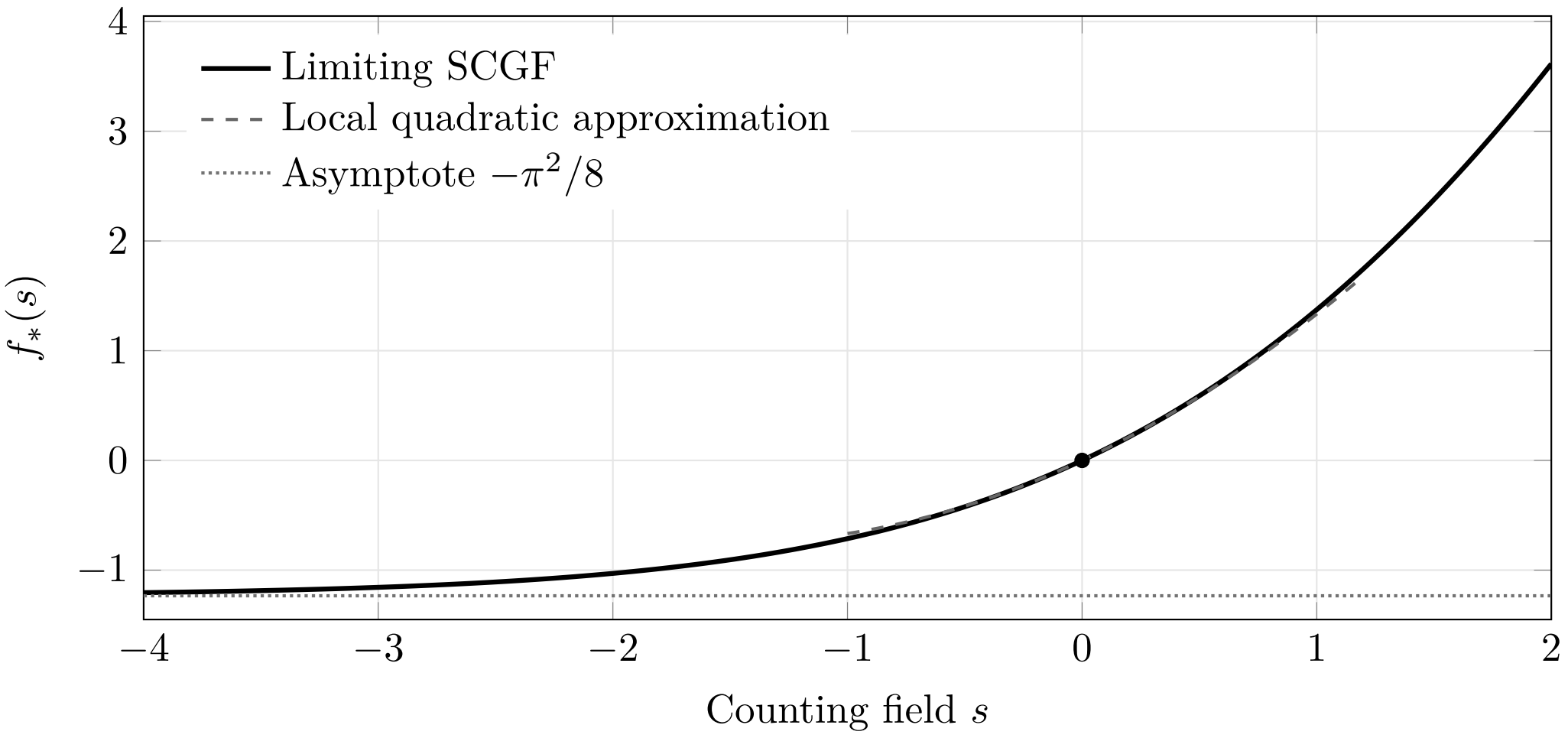
\begin{figure}[tbp]
\centering
\begin{tikzpicture}
\begin{axis}[
 width=0.86\linewidth,height=6.8cm,
 xmin=-4,xmax=2,ymin=-1.45,ymax=4.05,
 xlabel={Counting field $s$},ylabel={$f_*(s)$},
 xtick={-4,-3,-2,-1,0,1,2},ytick={-1,0,1,2,3,4},
 grid=major,grid style={black!10},
 tick label style={font=\small},label style={font=\small},
 legend style={at={(0.03,0.97)},anchor=north west,
   draw=none,fill=white,font=\small},
 legend cell align=left]
% Samples of the exact two-branch formula, including s=0.
\addplot[black,very thick,no marks] coordinates {
 (-4,-1.20509655313)
 (-3.96,-1.20393618947)
 (-3.92,-1.20272904652)
 (-3.88,-1.20147326238)
 (-3.84,-1.20016690304)
 (-3.8,-1.19880795972)
 (-3.76,-1.1973943461)
 (-3.72,-1.19592389558)
 (-3.68,-1.19439435837)
 (-3.64,-1.1928033985)
 (-3.6,-1.19114859075)
 (-3.56,-1.1894274175)
 (-3.52,-1.18763726549)
 (-3.48,-1.18577542246)
 (-3.44,-1.18383907374)
 (-3.4,-1.18182529867)
 (-3.36,-1.17973106704)
 (-3.32,-1.17755323534)
 (-3.28,-1.17528854293)
 (-3.24,-1.17293360817)
 (-3.2,-1.17048492442)
 (-3.16,-1.16793885588)
 (-3.12,-1.1652916335)
 (-3.08,-1.16253935065)
 (-3.04,-1.15967795873)
 (-3,-1.1567032628)
 (-2.96,-1.15361091697)
 (-2.92,-1.15039641982)
 (-2.88,-1.1470551097)
 (-2.84,-1.14358215999)
 (-2.8,-1.13997257422)
 (-2.76,-1.13622118123)
 (-2.72,-1.13232263017)
 (-2.68,-1.12827138555)
 (-2.64,-1.12406172217)
 (-2.6,-1.11968772003)
 (-2.56,-1.11514325928)
 (-2.52,-1.11042201506)
 (-2.48,-1.1055174524)
 (-2.44,-1.10042282111)
 (-2.4,-1.09513115067)
 (-2.36,-1.0896352452)
 (-2.32,-1.08392767841)
 (-2.28,-1.07800078871)
 (-2.24,-1.07184667427)
 (-2.2,-1.06545718828)
 (-2.16,-1.05882393431)
 (-2.12,-1.05193826175)
 (-2.08,-1.04479126147)
 (-2.04,-1.03737376158)
 (-2,-1.02967632349)
 (-1.96,-1.02168923809)
 (-1.92,-1.01340252224)
 (-1.88,-1.00480591551)
 (-1.84,-0.995888877203)
 (-1.8,-0.986640583708)
 (-1.76,-0.977049926227)
 (-1.72,-0.967105508839)
 (-1.68,-0.95679564699)
 (-1.64,-0.946108366403)
 (-1.6,-0.935031402463)
 (-1.56,-0.92355220007)
 (-1.52,-0.911657914017)
 (-1.48,-0.89933540991)
 (-1.44,-0.886571265649)
 (-1.4,-0.873351773506)
 (-1.36,-0.859662942818)
 (-1.32,-0.84549050332)
 (-1.28,-0.830819909137)
 (-1.24,-0.815636343458)
 (-1.2,-0.799924723902)
 (-1.16,-0.783669708601)
 (-1.12,-0.766855703001)
 (-1.08,-0.749466867393)
 (-1.04,-0.731487125192)
 (-1,-0.712900171939)
 (-0.96,-0.693689485059)
 (-0.92,-0.673838334336)
 (-0.88,-0.653329793127)
 (-0.84,-0.632146750272)
 (-0.8,-0.610271922712)
 (-0.76,-0.587687868761)
 (-0.72,-0.564377002041)
 (-0.68,-0.540321606014)
 (-0.64,-0.515503849104)
 (-0.6,-0.489905800353)
 (-0.56,-0.46350944557)
 (-0.52,-0.436296703932)
 (-0.48,-0.40824944498)
 (-0.44,-0.379349505951)
 (-0.4,-0.3495787094)
 (-0.36,-0.318918881035)
 (-0.32,-0.287351867714)
 (-0.28,-0.254859555537)
 (-0.24,-0.221423887952)
 (-0.2,-0.187026883833)
 (-0.16,-0.151650655428)
 (-0.12,-0.115277426139)
 (-0.08,-0.077889548044)
 (-0.04,-0.0394695191073)
 (0,0)
 (0.04,0.0405361695216)
 (0.08,0.082155954748)
 (0.12,0.124876110715)
 (0.16,0.168713167523)
 (0.2,0.213683416329)
 (0.24,0.259802896054)
 (0.28,0.307087380856)
 (0.32,0.355552368396)
 (0.36,0.405213068932)
 (0.4,0.456084395274)
 (0.44,0.508180953608)
 (0.48,0.561517035226)
 (0.52,0.616106609142)
 (0.56,0.671963315634)
 (0.6,0.72910046068)
 (0.64,0.787531011313)
 (0.68,0.847267591856)
 (0.72,0.908322481043)
 (0.76,0.970707610008)
 (0.8,1.03443456109)
 (0.84,1.0995145675)
 (0.88,1.16595851368)
 (0.92,1.23377693651)
 (0.96,1.3029800272)
 (1,1.3735776338)
 (1.04,1.44557926442)
 (1.08,1.51899409104)
 (1.12,1.59383095383)
 (1.16,1.67009836606)
 (1.2,1.74780451936)
 (1.24,1.82695728959)
 (1.28,1.90756424289)
 (1.32,1.98963264226)
 (1.36,2.07316945431)
 (1.4,2.15818135636)
 (1.44,2.24467474373)
 (1.48,2.33265573721)
 (1.52,2.42213019068)
 (1.56,2.51310369891)
 (1.6,2.60558160535)
 (1.64,2.69956901006)
 (1.68,2.79507077759)
 (1.72,2.89209154496)
 (1.76,2.99063572947)
 (1.8,3.09070753665)
 (1.84,3.19231096792)
 (1.88,3.29544982839)
 (1.92,3.40012773434)
 (1.96,3.50634812078)
 (2,3.61411424868)
};
\addlegendentry{Limiting SCGF}
\addplot[black!60,dashed,thick,domain=-1:1.2,samples=61]
 {x+x^2/3};
\addlegendentry{Local quadratic approximation}
\addplot[black!55,densely dotted,thick] coordinates
 {(-4,-1.233700550136)(2,-1.233700550136)};
\addlegendentry{Asymptote $-\pi^2/8$}
\addplot[only marks,mark=*,mark size=1.7pt,black,forget plot]
 coordinates {(0,0)};
\end{axis}
\end{tikzpicture}
\caption{Limiting SCGF in mean-normalized coordinates:
$f_*(s)=\lim_{n\to\infty}q^nF_n(s)/\mu_n$.
The solid curve is the exact limit in \eqref{eq:intro-main}; the
dashed curve is $s+s^2/3$, a local approximation near $s=0$.
The negative-field branch approaches $-\pi^2/8$ as $s\to-\infty$.
In the original $q^n$ normalization, $\Lambda(s)=\lambda f_*(s)$.}
\label{fig:limiting-scgf}
\end{figure}

To study large deviations, we keep the counting field $s$ fixed and define
\[
 F_n(s)=\frac1{q^n}\log\E e^{sC_n}.
\]
The result is the explicit, two-sided limit
\begin{equation}\label{eq:intro-main}
 F_n(s)\longrightarrow \lambda f_*(s),\qquad
 f_*(s)=\begin{cases}
 \tfrac12[\arcosh(e^s)]^2,&s\ge0,\\[2pt]
 -\tfrac12[\arccos(e^s)]^2,&s<0.
 \end{cases}
\end{equation}
Figure~\ref{fig:limiting-scgf} displays $f_*$.
The function in \eqref{eq:intro-main} belongs to a family that
appears in several transport models. To make the normalization
precise, write
\[
 \mathcal D(\omega)=
 \begin{cases}
 [\operatorname{arsinh}\sqrt\omega]^2,&\omega\ge0,\\
 -[\arcsin\sqrt{-\omega}]^2,&-1\le\omega<0.
 \end{cases}
\]
Lee, Levitov, and Yakovets~\cite{LLY1995} obtain the mean-normalized
shape $\mathcal D(e^s-1)$ in electron counting statistics for a diffusive
quantum wire in the metallic regime. Their disorder average is
taken on the logarithm of the counting function, so its
probabilistic interpretation differs from our logarithm of an
environmental expectation. For the open symmetric simple exclusion
process, Derrida, Dou\c{c}ot, and Roche~\cite{DDR2004} compute the
first four current cumulants and conjecture a formula for the limiting
cumulant generating function
$\mathcal D(\omega)$, with
\[
 \omega=\rho_a(1-\rho_b)(e^s-1)
       +\rho_b(1-\rho_a)(e^{-s}-1).
\]
Here $\rho_a,\rho_b$ are the reservoir densities. Full and empty
reservoirs give $\omega=e^s-1$. Bodineau and Derrida~\cite{BD2004}
derive this current-fluctuation formula using an additivity principle
for diffusive systems.

More recently, Vo Van Qui, Madrid, and coauthors~\cite{Madrid2026}
derive the counting statistics of charge carried by molecules diffusing
between two electrodes. In the diffusion-limited regime, where electrode
reactions are fast compared with diffusion across the gap, and with one
electrode keeping the molecules reduced, their mean-normalized long-time
cumulant generating function has the form
\[
 \frac1\rho\mathcal D\!\left(\rho(e^s-1)\right),
 \qquad0<\rho\le1,
\]
where $\rho$ is the oxidized fraction at the other electrode
\cite[Eq.~(5) and Supplementary Sec.~3.2]{Madrid2026}.
When the other electrode fully oxidizes the molecules, $\rho=1$ and this becomes
$\mathcal D(e^s-1)$. The formula follows from tilted-generator
and first-passage calculations for independent diffusing molecules.

The relation to our result includes both a change of counting
field and a factor of two:
\begin{equation}\label{eq:diffusive-function-identity}
 f_*(s)=\frac12\mathcal D(e^{2s}-1),\qquad s\in\mathbb R.
\end{equation}
Indeed,
\begin{align*}
 \operatorname{arsinh}\sqrt{e^{2s}-1}&=\arcosh(e^s),&&s\ge0,\\
 \arcsin\sqrt{1-e^{2s}}&=\arccos(e^s),&&s<0.
\end{align*}
Our even count $C_n$ counts individual crossing paths. Counting in units
of two paths instead replaces $s$ by $s/2$ and $\mu_n$ by $\mu_n/2$, giving
\begin{equation}\label{eq:intro-counting-normalization}
 \lim_{n\to\infty}
 \frac{\log\E e^{sC_n/2}}{\E(C_n/2)}
 =2f_*(s/2)=\mathcal D(e^s-1).
\end{equation}
Our independently proved $\Var(C_n)/\E C_n\to2/3$ therefore
becomes $\Var(C_n/2)/\E(C_n/2)\to1/3$ in this counting
convention, the Fano factor derived for metallic diffusive conductors
in~\cite{BB1992,Nagaev1992}. The correspondence concerns the limiting functions:
a static count of paths across random samples and a time-integrated
charge in a given system remain different observables.

A more directly geometric antecedent is the work of Nahum, Serna,
Somoza, and Ortu\~no~\cite{Nahum2013} on two-dimensional loop
models with crossings. At loop fugacity one these include a
Lorentz-mirrors description. Their spanning number $n_s$ counts
paths joining the boundaries of a cylinder. An exact identity
expresses $\langle(\cos\theta)^{n_s}\rangle$ as the ratio
$Z(\theta)/Z(0)$ of partition functions with twisted and untwisted
boundary conditions. For even cylinder circumference, their
Goldstone-phase sigma-model calculation gives a periodic sum of
Gaussian angular terms. Its leading exponent on $0\le\theta\le\pi/2$
is $-\langle n_s\rangle\theta^2/2$, with stiffness asymptotic
to the mean spanning number
\cite[Eqs.~(35)--(38)]{Nahum2013}.
Setting $\theta=\arccos(e^s)$ predicts the same negative-field
shape $-\tfrac12[\arccos(e^s)]^2$ per mean spanning number.
Their cumulant expansion predicts the variance-to-mean ratio $2/3$
and the third-cumulant-to-mean ratio $4/15$.
There the mean grows logarithmically with system size, whereas
our $d\ge3$ hierarchy has mean of order $q^n$.
The lattice-loop asymptotics rely on field theory and numerical
evidence.

In the hierarchy, independently coloring the ends of a pair gives
the field map, while fixing the number of endpoints on each side couples
the pairs. Controlling the cost of this conditioning is what allows us to
pass from the single-pair calculation to the crossing statistics of a block.

Section~\ref{sec:model} defines the model, summarizes the results and
explains the proof strategy. Sections~\ref{sec:mean}--\ref{sec:matching}
establish the mean, coupling and matching estimates used in
Section~\ref{sec:scgf} to prove the scalar recursion, SCGF convergence
and large deviations. Section~\ref{sec:variance} proves the variance
law and the first correction to the mean.

\section{Model, main results and proof strategy}\label{sec:model}

\subsection{Model and notation}

Fix a positive even integer $A_0$ and an integer $d\ge3$, and write
\[
 m=2^{d-1},\qquad q=\frac m2=2^{d-2}>1,\qquad A_n=A_0m^n.
\]

For nonnegative integers $a,b$ with $a+b$ even, let $\mathcal M_{a,b}$
be a uniformly sampled matching of $a$ labelled left endpoints
and $b$ labelled right endpoints, in which every endpoint belongs to
exactly one pair. We call an endpoint's side, left or
right, its color. Define the random variable
\[
 \Gamma_{a,b}=\#\{\text{pairs in }\mathcal M_{a,b}
                    \text{ with one endpoint on each side}\}.
\]
In particular, $\Gamma_{a,0}=\Gamma_{0,b}=0$, including the empty matching.
The definition includes odd $a,b$, as required when marking a crossing
and removing its endpoints. For random sizes $A,B$, the notation
$\Gamma_{A,B}$ means that, conditional on the sizes, a uniform matching
is sampled and its left--right pairs are counted.

The generation-zero count is $C_0=A_0$. To construct $C_{n+1}$, take $2m$
independent copies of $C_n$ and let $A,B$ be their sums over two groups
of $m$ copies.

We use the conditional recursion of Lefevere and
Tasaki~\cite[Eq.~(2)]{LT20C},
\[
 C_{n+1}\mid\{A=a,B=b\}\ \law\ \Gamma_{a,b}.
\]

For even inputs, their matching kernel~\cite[Eqs.~(3) and~(11)]{LT20C}
gives the conditional probability generating function
\begin{equation}\label{eq:kernel}
 H_{a,b}(z)=\E[z^{\Gamma_{a,b}}]=
 \sum_{\substack{0\le\ell\le\min(a,b)\\ \ell\ \mathrm{even}}}
 \frac{a!b!\,z^\ell}
 {(a+b-1)!!\,(a-\ell)!!\,(b-\ell)!!\,\ell!}.
\end{equation}
Here $(-1)!!=0!!=1$.
All counts are even, and $0\le C_n\le A_n$. We use
\begin{gather*}
 \mu_n=\E C_n,\qquad v_n=\Var C_n,\qquad
 W_n=\E(C_n-\mu_n)^4,\\
 G_n(z)=\E z^{C_n},\qquad M_n(s)=\E e^{sC_n}=G_n(e^s),\\
 F_n(s)=q^{-n}\log M_n(s),\qquad a_n=\mu_n/q^n.
\end{gather*}
Thus $s$ is the counting field and $z=e^s$ is the argument of the
probability generating polynomial. We set $0^0=1$, so that
$G_n(0)=\Pp(C_n=0)$. For $n\ge1$ this probability is positive, since
even input counts allow all endpoints to be paired on their own side.
We set $F_n(-\infty)=q^{-n}\log G_n(0)$ and use the field map
\[
 T(s)=\frac12\log\frac{1+e^s}{2},\qquad
 T(-\infty)=-\tfrac12\log2.
\]

We shall also use their exact formulas for the conditional mean $f$
and conditional variance $w$~\cite[Eqs.~(4)--(5)]{LT20C},
\begin{equation}\label{eq:conditional}
 f(a,b)=\frac{ab}{a+b-1},\qquad
 w(a,b)=\frac{2ab(a-1)(b-1)}{(a+b-3)(a+b-1)^2}.
\end{equation}
Both vanish if either input vanishes.

\subsection{Main results}

The results below hold for every positive even $A_0$ and every $d\ge3$.
\begin{enumerate}[label=\arabic*.,leftmargin=*,itemsep=0.6em]
\item The upper recursion of Lefevere and Tasaki gives convergence of
the normalized mean and the upper bound below (Lemma~\ref{lem:mean}).
Lemma~\ref{lem:positive} sharpens their lower bound. Together these give
\begin{equation}\label{eq:lambda-bounds}
 \mu_n/q^n\longrightarrow\lambda,\qquad
 A_0-\frac1{4(q-1)}<\lambda\le A_0+\frac1{3(q-1)}.
\end{equation}
Lemma~\ref{lem:mean-rate} further gives
$|\mu_n-\lambda q^n|\le2/(q-1)$ for every $n$.

\item In Theorem~\ref{thm:sizebias} we couple $C_n$ with its size-biased
version $C_n^{\mathrm s}$ so that $C_n^{\mathrm s}\le C_n+2$ almost surely
at every generation. Corollaries~\ref{cor:variance}
and~\ref{cor:fourth} give the moment bounds
\begin{equation}\label{eq:summary-moments}
 v_n\le2\mu_n,\qquad W_n\le12\mu_n^2+8\mu_n.
\end{equation}
Proposition~\ref{prop:global-cgf} gives, for every real $s$,
\[
 \mu_ns\le\log M_n(s)\le\frac{\mu_n}{2}(e^{2s}-1).
\]

\item In Proposition~\ref{prop:all-field-recursion} we prove the
approximate scalar recursion
\begin{equation}\label{eq:intro-map}
 F_n(s)=4F_{n-1}(T(s))+E_n(s),\qquad
 \sup_{s\in\mathbb R\cup\{-\infty\}}|E_n(s)|\longrightarrow0.
\end{equation}
The error is $O((n+1)q^{-n})$ uniformly on $s\ge0$, and
$O(((n+1)q^{-n})^{2/(d+2)})$ uniformly on $-\infty\le s\le0$.

\item In Theorem~\ref{thm:quantitative-scgf} we prove that
\begin{equation}\label{eq:full-scgf}
 F_n(s)\longrightarrow\lambda f_*(s),
\end{equation}
where $f_*$ is defined in \eqref{eq:intro-main} and
$f_*(-\infty)=-\pi^2/8$. For every fixed $R\ge0$, the theorem gives
\[
 \sup_{-\infty\le s\le R}|F_n(s)-\lambda f_*(s)|
 \le C_R\bigl((n+1)q^{-n}\bigr)^{2/(d+2)}.
\]
In particular, writing $e^s=\cos\theta$ on the negative half-line,
\begin{equation}\label{eq:angular-uniform}
 \sup_{0\le\theta\le\pi/2}
 \left|q^{-n}\log G_n(\cos\theta)+\frac{\lambda\theta^2}{2}\right|
 \longrightarrow0,
\end{equation}
including the zero-crossing rate
\begin{equation}\label{eq:zero-rate}
 \lim_{n\to\infty}q^{-n}\log\Pp(C_n=0)=-\frac{\lambda\pi^2}{8}.
\end{equation}

\item In Theorem~\ref{thm:ldp} we prove a full large-deviation
principle for $C_n/q^n$ at speed $q^n$. Its good rate function
$I_\lambda=(\lambda f_*)^*$ is explicit and strongly convex, with
sharp modulus $1/\lambda$. In Corollary~\ref{cor:quantitative-conjugate}
we prove that $I_n:=F_n^*$ converges to $I_\lambda$ at the rate
$O(((n+1)q^{-n})^{2/(d+2)})$, uniformly on every bounded interval
of nonnegative densities, including zero.

\item Proposition~\ref{prop:variance-law} proves the Lefevere--Tasaki
prediction $v_n/\mu_n\to2/3$. In Proposition~\ref{prop:correction} we obtain
\[
 \mu_n=\lambda q^n-\frac1{12(q-1)}+o(1).
\]
\end{enumerate}

By direct computation, the limiting function has the expansion
\[
 f_*(s)=s+\frac{s^2}{3}+\frac{2s^3}{45}
                  -\frac{s^4}{315}+O(s^5).
\]
If the derivatives of $F_n$ at zero converge to those of $\lambda f_*$,
this expansion gives $4/15$ and $-8/105$ for the limits of the third
and fourth cumulants divided by $\mu_n$. Lefevere and Tasaki state
these predictions in their discussion of cubic and quartic corrections
to the Gaussian law, with a derivation announced in a companion
paper~\cite[Supplemental Material, Sec.~SM.3.6, Eq.~(SM.21)]{LT20C}. Convergence of the derivatives
of order three and higher remains open here. Related crossing
statistics appear in \cite[Eqs.~(35)--(38)]{Nahum2013}.

A central limit theorem at scale $q^{n/2}$, with candidate
variance $2\lambda/3$, remains to be proved. Hierarchical sequences
generated by deterministic maps were studied in~\cite{Shneiberg1986};
central limit theorems and quantitative normal approximations,
including applications to hierarchical resistor networks, appear
in~\cite{WW2001,Goldstein2004}. Here the matching step introduces
additional randomness conditional on the input counts.

In the marginal dimension $d=2$, Lefevere and Tasaki prove
$\mu_n\le A_0+n/3$~\cite[End Matter, Theorem~1]{LT20C}.
Their Gaussian closure predicts
$\mu_n\sim n/12$ and $v_n\sim n/18$~\cite[Eq.~(10) and Supplemental
Material, Sec.~SM.3.5]{LT20C}, suggesting the normalization $C_n/n$.
The size-biased domination and its finite-generation moment and
exponential bounds also apply in this dimension. The positivity
estimate for $\lambda$ and the geometric summations in
Sections~\ref{sec:mean} and~\ref{sec:scgf} require $q>1$.

\subsection{Proof strategy}\label{sec:strategy}

Each generation combines $2m=2^d$ independent blocks: $m$ are pooled
on each side, and the two pools are joined by uniform matching.
With the initial length chosen as one, doubling all linear dimensions
gives
\begin{equation}\label{eq:rg-transport-scale}
 L_n=2^n,\qquad A_n=A_0m^n,\qquad
 \frac{A_n}{L_n}=A_0q^n,\qquad q=\frac m2.
\end{equation}
Thus $q^n$ is proportional to the cross-section divided by the length.
For two nonempty pools, the conditional mean in \eqref{eq:conditional} is
\[
 \E[C_n\mid A=a,B=b]=\frac{ab}{a+b}
             \left(1+\frac1{a+b-1}\right).
\]
Lefevere and Tasaki identify the leading term $ab/(a+b)$ with the
conductance of two resistors in series~\cite{LT20C}. Substituting
two balanced pools of size $m\mu_{n-1}$ then suggests
$\mu_n\simeq q\mu_{n-1}$. Their estimates for fluctuating pool sizes
are the starting point of Section~\ref{sec:mean}.

Write $p_n(\ell)=\Pp(C_n=\ell)$. For a probability mass function $p$
on the nonnegative even integers, let $p^{*m}$ be its $m$-fold
convolution. If each child count has law $p$, the two pool sizes are
independent with common law $p^{*m}$. Conditioning on their sizes
gives the recursion of~\cite[Eq.~(2)]{LT20C},
\begin{equation}\label{eq:distributional-rg}
 p_{n+1}=\mathcal M p_n,\qquad
 (\mathcal M p)(\ell)=\sum_{a,b\in2\mathbb Z_{\ge0}}
 p^{*m}(a)p^{*m}(b)\,\Pp(\Gamma_{a,b}=\ell).
\end{equation}
Here $\Pp(\Gamma_{a,b}=\ell)$ is the probability that a uniform
matching of $a$ left and $b$ right endpoints has exactly $\ell$
left--right pairs. By \eqref{eq:kernel}, for the even pool sizes in
the sum,
\[
 \Pp(\Gamma_{a,b}=\ell)=
 \begin{cases}
 \displaystyle\frac{a!\,b!}
 {(a+b-1)!!\,(a-\ell)!!\,(b-\ell)!!\,\ell!},
     & 0\le\ell\le\min(a,b),\quad \ell\ \text{even},\\[5pt]
 0, & \text{otherwise}.
 \end{cases}
\]
We seek bounds on the exponential moments that can be propagated
through \eqref{eq:distributional-rg}.

Size biasing provides the initial bounds. For a nonnegative variable
$X$ with positive finite mean, its size-biased version $X^{\mathrm s}$
satisfies $\E\varphi(X^{\mathrm s})=\E[X\varphi(X)]/\E X$ for bounded $\varphi$.
Arratia and Baxendale~\cite[Corollary~2.1 and Proposition~4.1]{AB2015}
show that, for $c>0$, the stochastic domination
\begin{equation}\label{eq:general-c}
 X^{\mathrm s}\st X+c
\end{equation}
ensures finite exponential moments and the bound
\begin{equation}\label{eq:general-c-mgf}
 \log\E e^{sX}\le\frac{\E X}{c}(e^{cs}-1),
 \qquad s\in\mathbb R.
\end{equation}
Here $\st$ denotes the usual stochastic order. By the quantile coupling,
\eqref{eq:general-c} is equivalent to the existence of a coupling with
$X^{\mathrm s}\le X+c$ almost surely, the hypothesis used
in~\cite{AB2015}. The same domination
also gives $\Var(X)\le c\E X$ by the size-bias identity.
This motivates constructing a coupling of $C_n$ and $C_n^{\mathrm s}$
with $C_n^{\mathrm s}\le C_n+2$. Subsection~\ref{subsec:coupling}
gives the construction and proves that the increment $2$ is preserved
at every generation. Together with Jensen's inequality,
\eqref{eq:general-c-mgf} then gives
\begin{equation}\label{eq:strategy-global}
 a_ns\le F_n(s)\le a_ng(s),\qquad g(s)=\tfrac12(e^{2s}-1).
\end{equation}

To propagate these bounds, fix the pool sizes $a,b$ and assign their
endpoints in uniformly random order to $N=(a+b)/2$ prescribed pairs
of slots. The colors have the law of independent fair left--right
choices conditioned on exactly $a$ left endpoints. Before conditioning,
each pair has opposite colors with probability $1/2$, independently
of the other pairs. Its generating factor is $r(z)=(1+z)/2$, so
\begin{equation}\label{eq:rg-source-map}
 r(e^s)^N=e^{(a+b)T(s)}.
\end{equation}
Averaging over the $2m$ independent child counts and dividing the
logarithm by $q^n$ gives the map
\begin{equation}\label{eq:pressure-rg}
 (\mathcal S F)(s)=\frac{2m}{q}F(T(s))=4F(T(s)),
 \qquad T'(0)=\frac14.
\end{equation}
The remaining task is to control the conditioning that distinguishes
the true matching law from these independent pairs.

Lemma~\ref{lem:color} expresses the correction in \eqref{eq:color}
as a ratio of probabilities for the left total. When $a=b$, symmetry
and Cauchy--Schwarz give a polynomial lower bound on this ratio.
Retaining only equal pools and applying Cauchy--Schwarz again yields
the lower estimate \eqref{eq:lower-scalar}. For $s\ge0$, a binomial
estimate gives a polynomial upper bound for every $a,b$. These bounds
prove the positive-field recursion estimate \eqref{eq:positive-scalar}.

For $s<0$, unequal pools can increase the matching weight by an
exponential factor. With $N=(a+b)/2$ and $v=(a-b)/(a+b)$, the bound
\eqref{eq:kernelupper} contains $e^{N\KL(v)}$, where $\KL(v)$ is
the relative entropy of the sign distribution $((1+v)/2,(1-v)/2)$
with respect to a fair sign. We control this factor using the
probabilities of the two pool sizes. If their log moment generating
function is bounded above by $K$ up to an additive error, exponential
Markov bounds express these probabilities in terms of $K^*$.
Lemma~\ref{lem:entropyconvexity} shows that the condition $K''\le2K'$
implies
\[
 K^*(a)+K^*(b)-2K^*(N)\ge N\KL(v).
\]
Thus the additional probability cost of unequal pools compensates
for their larger matching weight, including when one pool is empty.

The initial upper bound $g$ satisfies $g''=2g'$. Positive scaling
and composition with $T$ preserve the inequality $K''\le2K'$,
as proved in Proposition~\ref{prop:iterable-envelope}. Consequently
the upper bound propagates according to \eqref{eq:unscaled-step},
with a controlled additive error at each generation. Starting from
\eqref{eq:strategy-global} at generation $n-j$ and iterating this
upper bound and the lower bound \eqref{eq:lower-scalar} gives the
two-sided estimates \eqref{eq:windows}. Both estimates evaluate
the initial bounds at the same field $T^{\circ j}(s)$.

The iterated field has explicit expressions. The half-angle identities
give
\begin{align}
 T(\log\cosh u)&=\log\cosh(u/2),&&u\ge0,
 \label{eq:rg-hyperbolic-coordinate}\\
 T(\log\cos\theta)&=\log\cos(\theta/2),
 &&0\le\theta<\pi/2.\label{eq:rg-real-coordinate}
\end{align}
In either variable the map \eqref{eq:pressure-rg} sends $P(w)$ to
$4P(w/2)$. Its quadratic coefficient is determined by the derivative
at $s=0$, since $\log\cosh u=u^2/2+O(u^4)$ and
$\log\cos\theta=-\theta^2/2+O(\theta^4)$.

\begin{remark}[Solutions of the limiting recursion]
\label{rem:rg-fixedpoint}
Suppose $F:\mathbb R\to\mathbb R$ satisfies
$F(s)=4F(T(s))$ and $F(s)=a s+o(s)$ as $s\to0$.
Then $F(s)=a f_*(s)$ for every real $s$.

To see this, the equation at zero gives $F(0)=0$. For $s>0$ set
$u=\arcosh(e^s)$, and for $s<0$ set $\theta=\arccos(e^s)$.
By \eqref{eq:rg-hyperbolic-coordinate} and \eqref{eq:rg-real-coordinate},
\[
 s_j=\Tin{j}(s)=
 \begin{cases}
 \log\cosh(u/2^j),&s>0,\\
 \log\cos(\theta/2^j),&s<0.
 \end{cases}
\]
The quadratic expansions give $4^j s_j\to f_*(s)$.
Iteration gives $F(s)=4^jF(s_j)$, whose right-hand side converges
to $a f_*(s)$ by the assumption at zero.

The derivative at zero is essential: for $u>0$, the equation
$P(u)=4P(u/2)$ also admits $P(u)=u^2L(\log_2u)$ with any
one-periodic function $L$. A nonconstant $L$ prevents the existence
of that derivative in the original variable $s$.
\end{remark}

To prove convergence, we use \eqref{eq:windows} directly. For fixed
$j$, the accumulated errors vanish as $n\to\infty$ and
$a_{n-j}\to\lambda$. Letting $j\to\infty$, the upper and lower
bounds both approach $\lambda f_*$. Choosing $j$ as a function
of $n$ instead gives the quantitative estimate
\eqref{eq:quantitative-scgf}. Comparing $F_n(s)$ and
$4F_{n-1}(T(s))$ through the same earlier generation also proves
the approximate scalar recursion \eqref{eq:intro-map}.
Both conclusions therefore follow from \eqref{eq:windows}; the
vanishing one-step error in \eqref{eq:intro-map} alone would not
suffice, because iteration multiplies earlier errors by powers of four.
The limiting SCGF yields the rate function \eqref{eq:rate} and the
large-deviation principle of Subsection~\ref{sec:ldp}. The moment bounds
from the coupling also give separate proofs of the variance asymptotics
and the first correction to the mean in Section~\ref{sec:variance}.

\section{Convergence and positivity of the normalized mean}\label{sec:mean}

We first establish a marking identity, then give direct proofs of the
upper mean bound and reciprocal-moment estimates of Lefevere and
Tasaki used below.

For positive integers $a,b$ with $a+b$ even, fix a particular
left--right pair. It is present in a uniform matching with probability
$1/(a+b-1)$. Removing that pair leaves a uniform matching of the
remaining endpoints, since each such matching extends uniquely to one
containing the prescribed pair. Summing over the $ab$ possible marked
pairs gives, for every test function $\varphi$,
\begin{equation}\label{eq:marked-pair}
 \E\bigl[\Gamma_{a,b}\varphi(\Gamma_{a,b})\bigr]
 =\frac{ab}{a+b-1}\,
   \E\varphi\bigl(1+\Gamma_{a-1,b-1}\bigr).
\end{equation}
This identity holds for both even and odd input sizes. Taking
$\varphi\equiv1$ recovers the conditional mean in \eqref{eq:conditional};
when either input is zero, the mean vanishes directly.

\begin{lemma}[Consequence of the Lefevere--Tasaki upper bound]\label{lem:mean}
With $c=1/[3(q-1)]$, the sequence $(\mu_n+c)/q^n$ is nonincreasing.
Consequently, $\mu_n/q^n$ converges to a limit $\lambda$ with
$0\le\lambda\le A_0+c$.
\end{lemma}
\begin{proof}
For even $a,b\ge0$, put $S=a+b$ and $D=a-b$. With ratios having
zero denominator set to zero, the conditional mean decomposes as
\begin{equation}\label{eq:mean-decomposition}
 f(a,b)=\frac S4-\frac{D^2}{4S}+r,\qquad
 r=\frac{ab}{S(S-1)}.
\end{equation}
If $S\ge4$, then $0\le r\le S/[4(S-1)]\le1/3$. If $S\le2$,
evenness gives $ab=0$, hence $r=0$. For the independent pools $A,B$
formed from $m$ copies of $C_n$, $\E(A+B)=2m\mu_n$, so
\[
 \mu_{n+1}=\E f(A,B)\le\frac{\E(A+B)}4+\frac13
 =q\mu_n+\frac13.
\]
This recovers the upper recursion of~\cite[End Matter, Eq.~(18)]{LT20C}.
Since $(q-1)c=1/3$, it reads
$\mu_{n+1}+c\le q(\mu_n+c)$. Dividing by $q^{n+1}$ gives
a nonincreasing nonnegative sequence with initial value $A_0+c$.
Since $cq^{-n}\to0$, its limit is also the limit of $\mu_n/q^n$.
\end{proof}

The lower bound in~\cite[End Matter, Theorem~3]{LT20C} gives
$\lambda\ge A_0+1-(m-1)^2/[2(m-2)]$ when this coefficient is
positive. For $m=2q$ the coefficient is
$A_0-(q-1)-1/[4(q-1)]$. We improve it by iterating the
reciprocal-moment estimate in its rational form.

\begin{lemma}\label{lem:positive}
Put $\eta_n=\E[(1+C_n)^{-1}]$ and $y_n=\eta_n^{-1}-1$.
At every generation $N\ge0$,
\begin{equation}\label{eq:restart-lower}
 \lambda\ge q^{-N}
 \left(y_N-\frac1{4(q-1)}+\frac1{4q(2my_N+1)}\right).
\end{equation}
In particular, since $y_0=A_0$,
\begin{equation}\label{eq:positive-bound}
 \lambda\ge A_0-\frac1{4(q-1)}+\frac1{4q(2mA_0+1)}
          > A_0-\frac1{4(q-1)}>0.
\end{equation}
\end{lemma}
\begin{proof}
Let $A,B$ be the independent pools, each formed from $m$ copies of
$C_n$, and put $u_n=\E[(1+A)^{-1}]$. We derive the reciprocal
identity and pooled estimate of~\cite[End Matter, Eqs.~(24)--(25)]{LT20C}.
For even $a,b\ge0$, the odd-input count $\Gamma_{a+1,b+1}$ is at
least one almost surely: after removing its crossing pairs, the
remaining number of endpoints on either side must be even. Apply
\eqref{eq:marked-pair} at $(a+1,b+1)$ with $\varphi(x)=1/x$ for
$x>0$. Its left-hand side is one, and therefore
\begin{equation}\label{eq:reciprocal-matching}
 \E\frac1{1+\Gamma_{a,b}}
 =\frac{a+b+1}{(a+1)(b+1)}
 =\frac1{1+a}+\frac1{1+b}-\frac1{(1+a)(1+b)}.
\end{equation}
Averaging over $A,B$ and using independence gives
$\eta_{n+1}=2u_n-u_n^2$.

For the pooled estimate, let $X_1,X_2$ be independent nonnegative
random variables and write $\phi_i=(1+X_i)^{-1}\in(0,1]$. Then
\[
 \frac1{1+X_1+X_2}=h(\phi_1,\phi_2),\qquad
 h(v_1,v_2)=\frac{v_1v_2}{v_1+v_2-v_1v_2}.
\]
For fixed $v_2$, this is $v_1/[1+(v_2^{-1}-1)v_1]$, a concave
function of $v_1$; symmetry gives concavity in $v_2$ separately.
Independence and two applications of Jensen's inequality yield
$\E h(\phi_1,\phi_2)\le h(\E\phi_1,\E\phi_2)$.
Consequently, with $y(X)=(\E[(1+X)^{-1}])^{-1}-1$,
\[
 y(X_1+X_2)\ge y(X_1)+y(X_2).
\]
Induction over the $m$ independent children gives $y(A)\ge my_n$,
or
\begin{equation}\label{eq:pooled-reciprocal}
 u_n\le\frac1{1+my_n}
       =\frac{\eta_n}{m-(m-1)\eta_n}.
\end{equation}
The function $u\mapsto 2u-u^2$ increases on $[0,1]$, so
$\eta_{n+1}\le(1+2my_n)/(1+my_n)^2$. Taking the reciprocal and
subtracting one gives
\[
 y_{n+1}\ge\frac{(my_n)^2}{1+2my_n}
          =q y_n-\frac14+\frac1{4(2my_n+1)}.
\]
Divide by $q^{n+1}$ and sum from $n=N$ to $k-1$, retaining the
positive last term at $n=N$. For every $k>N$ this gives
\[
 q^{-k}y_k\ge q^{-N}y_N
 -\frac14\sum_{n=N}^{k-1}q^{-n-1}
 +\frac{q^{-N-1}}{4(2my_N+1)}.
\]
Jensen's inequality gives $y_k\le\mu_k$. Letting $k\to\infty$ and
summing the geometric series proves \eqref{eq:restart-lower}.
Taking $N=0$ proves \eqref{eq:positive-bound}.
\end{proof}

\section{Size-biased coupling and moment bounds}\label{sec:sizebias}

We prove a size-bias domination with an increment uniform in the
generation and derive its moment and exponential bounds. Concentration
via bounded size-bias couplings was developed by Ghosh and
Goldstein~\cite{GG2011}. For the exponential bounds we follow
Arratia and Baxendale~\cite[Proposition~4.1]{AB2015}. These bounds
will be used in the matching estimates of Section~\ref{sec:matching}.

\subsection{Stochastic order and size biasing}

We recall the basic size-bias facts used below; see
\cite{GR1996,AGK2019} for general constructions and further background.

\begin{definition}[Usual stochastic order]
For real-valued random variables $X,Y$, we write $X\st Y$ if
\[
 \Pp(X\ge x)\le\Pp(Y\ge x)\qquad(x\in\mathbb R).
\]
\end{definition}
Equivalently, $\E \varphi(X)\le\E \varphi(Y)$ for every bounded increasing
function $\varphi$; the inequality also holds whenever both expectations
exist, and reverses for decreasing $\varphi$. This order is equivalent to
the existence of a coupling with $X\le Y$ almost surely. One such
coupling uses a common uniform variable $U$ and the generalized
quantiles $F_X^{-1}(U),F_Y^{-1}(U)$.

\begin{definition}[Size-biased law]
The size-biased version $C_n^{\mathrm s}$ has distribution
\begin{equation}\label{eq:size-biased-pmf}
 \Pp(C_n^{\mathrm s}=k)
 =\frac{k}{\mu_n}\Pp(C_n=k).
\end{equation}
Equivalently, for every integrable test function $\varphi$,
\begin{equation}\label{eq:size-biased-test}
 \E \varphi(C_n^{\mathrm s})
 =\frac{1}{\mu_n}\E[C_n \varphi(C_n)].
\end{equation}
\end{definition}

Size biasing favors configurations with more crossings.  In particular,
\begin{equation}\label{eq:size-biased-mean}
 \E C_n^{\mathrm s}
 =\frac{\E C_n^2}{\mu_n}
 =\mu_n+\frac{v_n}{\mu_n}.
\end{equation}

More generally, any nonnegative $X$ with positive finite mean satisfies
\begin{equation}\label{eq:X-to-size-bias}
 X\st X^{\mathrm s}.
\end{equation}
For increasing $\varphi$, the covariance $\Cov(X,\varphi(X))$ is nonnegative, so
\[
 \E \varphi(X^{\mathrm s})-\E \varphi(X)
 =\frac{\Cov(X,\varphi(X))}{\E X}\ge0.
\]

\subsection{Uniform size-biased coupling}\label{subsec:coupling}

We will need the following two lemmas for the next theorem.

\begin{lemma}[Stability under independent sums]\label{lem:sums}
Let $X_1,\ldots,X_m$ be independent nonnegative random variables with
positive finite means. If
\[
 X_i^{\mathrm s}\st X_i+2
 \qquad(1\le i\le m),
\]
then for $S=\sum_{i=1}^mX_i$,
\begin{equation}\label{eq:sum-domination}
 S^{\mathrm s}\st S+2.
\end{equation}
\end{lemma}

\begin{proof}
Use the standard independent-sum size-bias construction
\cite{GR1996,AGK2019}: choose an index $J$, independently of the
summands, with probabilities
\[
 \Pp(J=i)=\frac{\E X_i}{\E S},
\]
and replace only that summand by its size-biased version.  Thus
\[
 S^{\mathrm s}\law
 \sum_{i\ne J}X_i+X_J^{\mathrm s}.
\]
Couple $X_J^{\mathrm s}$ with $X_J$ so that
$X_J^{\mathrm s}\le X_J+2$.  All other summands are unchanged;
therefore $S^{\mathrm s}\le S+2$ in the resulting coupling.
\end{proof}

For identically distributed summands, $J$ is uniform on
$\{1,\ldots,m\}$.

\begin{lemma}[Decreasing tilt]\label{lem:tilt}
Let $X$ have distribution $p(k)$.  If $w(k)\ge0$ is decreasing, with
$0<\E w(X)<\infty$, and $X_w$ has the tilted law
\[
 \Pp(X_w=k)=\frac{w(k)p(k)}{\E w(X)},
\]
then
\begin{equation}\label{eq:tilt-domination}
 X_w\st X.
\end{equation}
\end{lemma}

\begin{proof}
For increasing $\varphi$ and decreasing $w$, the covariance
$\Cov(\varphi(X),w(X))$ is nonpositive. Hence
\[
 \E \varphi(X_w)=\frac{\E[\varphi(X)w(X)]}{\E w(X)}\le\E \varphi(X).
\]
\end{proof}

\begin{theorem}[Uniform size-bias domination]\label{thm:sizebias}
In the hierarchical model with uniform matching and deterministic,
positive even initial count $C_0=A_0$,
\begin{equation}\label{eq:main-domination}
 C_n^{\mathrm s}\st C_n+2\qquad\text{for every }n\ge0.
\end{equation}
\end{theorem}
\begin{proof}
We argue by induction. At generation zero, $C_0^{\mathrm s}=C_0=A_0$.
Assume $C_n^{\mathrm s}\st C_n+2$. To prove the next step, it suffices
to couple an output $C_{\mathrm{out}}\law C_{n+1}$ with its size-biased
version so that
\[
 C_{\mathrm{out}}^{\mathrm s}\le C_{\mathrm{out}}+2
 \qquad\text{almost surely}.
\]

Let the original independent input pools be
\begin{equation}\label{eq:pools}
 A=\sum_{i=1}^{m}C_n^{(i)},\qquad
 B=\sum_{i=1}^{m}\widetilde C_n^{(i)},\qquad m=2^{d-1},
\end{equation}
where all summands are independent copies of $C_n$. Write
\[
 p(a)=\Pp(A=a)=\Pp(B=a),\qquad
 C_{\mathrm{out}}=\Gamma_{A,B},\qquad
 \mu_{\mathrm{out}}=\E C_{\mathrm{out}}.
\]
Since $\mu_n>0$, independence gives $\Pp(A>0,B>0)>0$; the
conditional mean $ab/(a+b-1)$ is positive when $a,b\ge1$, so
$\mu_{\mathrm{out}}>0$.
Recall the marking identity \eqref{eq:marked-pair} proved in
Section~\ref{sec:mean}. Dividing it by
$\E\Gamma_{a,b}=ab/(a+b-1)$ identifies the size-biased law for
either parity,
\begin{equation}\label{eq:fixed-size-biased-matching}
 \Gamma_{a,b}^{\mathrm s}\law 1+\Gamma_{a-1,b-1}.
\end{equation}

For random inputs, conditioning on $A,B$ in
\eqref{eq:marked-pair} yields
\begin{equation}\label{eq:weighted-input-sum}
 \E \varphi(C_{\mathrm{out}}^{\mathrm s})
 =\frac1{\mu_{\mathrm{out}}}
   \sum_{a,b\ge1}p(a)p(b)\frac{ab}{a+b-1}
       \E \varphi\bigl(1+\Gamma_{a-1,b-1}\bigr).
\end{equation}
The terms with an empty pool vanish. Define $(A',B')$ by
\begin{equation}\label{eq:reweighted-joint}
 \Pp(A'=a,B'=b)
 =\frac{p(a)p(b)}{\mu_{\mathrm{out}}}\frac{ab}{a+b-1},
 \qquad a,b\ge1.
\end{equation}
This is a probability law because the weights sum to
$\E C_{\mathrm{out}}/\mu_{\mathrm{out}}=1$. We have obtained
\begin{equation}\label{eq:out-with-primed-inputs}
 C_{\mathrm{out}}^{\mathrm s}\law 1+\Gamma_{A'-1,B'-1}.
\end{equation}
We construct $A,B,A',B'$ on one space, preserving the original
product law of $(A,B)$ and the joint law \eqref{eq:reweighted-joint}
of $(A',B')$, with $A'\le A+2$ and $B'\le B+2$ almost surely.
These inequalities will allow insertion followed by thinning of the
matching and hence the required coupling of the outputs.

To express \eqref{eq:reweighted-joint} as a mixture of product laws, use
\begin{equation}\label{eq:denominator-integral}
 \frac1{a+b-1}=\int_0^1r^{a+b-2}\,dr
\end{equation}
to factor the reweighted law as
\[
 \Pp(A'=a,B'=b)=\frac1{\mu_{\mathrm{out}}}
 \int_0^1[ap(a)r^{a-1}][bp(b)r^{b-1}]\,dr.
\]
Normalize each factor to obtain, for $0<r<1$,
\begin{equation}\label{eq:conditional-input}
 p_r(a)=\frac{ap(a)r^{a-1}}{\sum_{k\ge1}kp(k)r^{k-1}},\qquad a\ge1.
\end{equation}
Collecting the normalizing factors gives
\begin{equation}\label{eq:r-density}
 w(r)=\frac{\bigl(\sum_{k\ge1}kp(k)r^{k-1}\bigr)^2}
             {\mu_{\mathrm{out}}},\qquad 0<r<1,
\end{equation}
and hence
\begin{equation}\label{eq:mixture-formula}
 \Pp(A'=a,B'=b)=\int_0^1w(r)p_r(a)p_r(b)\,dr.
\end{equation}
Summing over $a,b$ shows that $\int_0^1w(r)\,dr=1$.
Thus we may sample $R$ with density $w$ and, given $R=r$, take
$A',B'$ independently with mass function $p_r$.

Lemma~\ref{lem:sums} transfers the induction hypothesis to the pools:
\begin{equation}\label{eq:A-B-domination}
 A^{\mathrm s}\st A+2,\qquad B^{\mathrm s}\st B+2.
\end{equation}
If $p^{\mathrm s}(a)=ap(a)/\E A$, then
\begin{equation}\label{eq:p-r-as-tilt}
 p_r(a)=\frac{r^{a-1}p^{\mathrm s}(a)}
                   {\E[r^{A^{\mathrm s}-1}]}.
\end{equation}
Since $a\mapsto r^{a-1}$ is decreasing, Lemma~\ref{lem:tilt} gives
\begin{equation}\label{eq:conditional-domination}
 A'\mid\{R=r\}\st A^{\mathrm s}\st A+2,
 \qquad
 B'\mid\{R=r\}\st B^{\mathrm s}\st B+2.
\end{equation}
Let $F$ be the cumulative distribution function of $p$, and $F_r$
that of $p_r$. Independently of $R$, take independent uniform
variables $U,V$ on $(0,1)$ and set
\begin{equation}\label{eq:explicit-quantile-construction}
 \begin{aligned}
 A&=F^{-1}(U),&\qquad A'&=F_R^{-1}(U),\\
 B&=F^{-1}(V),&\qquad B'&=F_R^{-1}(V).
 \end{aligned}
\end{equation}
This gives $(A,B)$ law $p\otimes p$ and, conditional on $R=r$,
$(A',B')$ law $p_r\otimes p_r$. Thus \eqref{eq:mixture-formula}
gives the required joint law, while \eqref{eq:conditional-domination}
and the common quantiles give
\begin{equation}\label{eq:input-coupling}
 A'\le A+2,\qquad B'\le B+2\qquad\text{almost surely}.
\end{equation}

We now condition on $R,U,V$, fixing all four sizes, and use fresh
randomness to construct three uniform matchings. Denote their crossing
counts by $\Gamma_1,\Gamma_2,\Gamma_3$.

First sample a uniform matching of the $A$ left and $B$ right endpoints.
Its crossing count satisfies
\[
 \Gamma_1\law\Gamma_{A,B}\law C_{\mathrm{out}}.
\]

Add a left endpoint $u$ and a right endpoint $v$. Choose the partner
of $u$ uniformly among the other $A+B+1$ endpoints. If it is $v$,
add the pair $(u,v)$. If it is an old endpoint $x$ with partner $y$,
replace $(x,y)$ by $(u,x)$ and $(v,y)$.

The new matching is uniform: from any prescribed resulting matching,
deleting $u,v$ and reconnecting their old partners when necessary
recovers the unique original matching and the unique choice of the
partner of $u$. All these choices have equal probability. Inserting two endpoints
of opposite colors changes the crossing count by $+1$ or $-1$, so
\[
 \Gamma_2\law\Gamma_{A+1,B+1},\qquad
 \Gamma_2\le\Gamma_1+1\quad\text{almost surely}.
\]

Next reduce the pool sizes from $(A+1,B+1)$ to $(A'-1,B'-1)$.
The numbers of endpoints to remove, $A+2-A'$ and $B+2-B'$, are
even and, by \eqref{eq:input-coupling}, nonnegative.
Remove endpoints in prescribed same-color pairs, chosen from their
labels independently of the matching. For each pair $u,v$, delete
their common edge if they are matched together. Otherwise, if their
partners are $x,y$, delete $(u,x),(v,y)$ and join $x$ to $y$.

Each deletion preserves uniformity. If there are $N$ endpoints before
a deletion, every matching of the remaining $N-2$ endpoints has
$N-1$ preimages: one pairs $u$ to $v$, and the others insert $u,v$
into one of its $(N-2)/2$ edges in either orientation. The crossing
count stays the same or decreases by two because the removed endpoints
have the same color. Iterating gives
\[
 \Gamma_3\law\Gamma_{A'-1,B'-1},\qquad
 \Gamma_3\le\Gamma_2\quad\text{almost surely}.
\]
By \eqref{eq:out-with-primed-inputs}, the coupled outputs
$C_{\mathrm{out}}=\Gamma_1$ and
$C_{\mathrm{out}}^{\mathrm s}=1+\Gamma_3$ satisfy
\[
 C_{\mathrm{out}}=\Gamma_1
 \ge\Gamma_2-1\ge\Gamma_3-1=C_{\mathrm{out}}^{\mathrm s}-2
 \qquad\text{almost surely}.
\]
Thus
\begin{equation}\label{eq:matching-preserves}
 C_{\mathrm{out}}^{\mathrm s}\st C_{\mathrm{out}}+2,
\end{equation}
which proves the induction step and the theorem.
\end{proof}

Together with \eqref{eq:X-to-size-bias}, this yields
\begin{equation}\label{eq:sandwich}
 C_n\st C_n^{\mathrm s}\st C_n+2.
\end{equation}
By taking all three generalized quantiles with the same uniform random
variable, one may realize this sandwich in a common coupling:
\begin{equation}\label{eq:triple-coupling}
 C_n\le C_n^{\mathrm s}\le C_n+2
 \qquad\text{almost surely}.
\end{equation}
Since all counts are even-valued, their difference under this coupling
belongs to $\{0,2\}$.

\subsection{Moment bounds}

The domination property yields uniform moment estimates.

\begin{corollary}[Uniform variance bound]\label{cor:variance}
At every generation,
\begin{equation}\label{eq:variance-bound}
 v_n\le2\mu_n.
\end{equation}
\end{corollary}

\begin{proof}
By stochastic domination,
$\E C_n^{\mathrm s}\le\mu_n+2$.  Using
\eqref{eq:size-biased-mean},
\[
 \mu_n+\frac{v_n}{\mu_n}\le\mu_n+2,
\]
which proves the claim.
\end{proof}

\begin{lemma}[Uniform error of the limiting mean]\label{lem:mean-rate}
For every $n\ge0$,
\begin{equation}\label{eq:mean-rate}
 -\frac1{3(q-1)}\le\mu_n-\lambda q^n\le\frac2{q-1}.
\end{equation}
In particular, $|a_n-\lambda|\le 2q^{-n}/(q-1)$, where
$a_n=\mu_n/q^n$.
\end{lemma}
\begin{proof}
Use the pooled inputs at generation $n+1$ and put
$\nu=m\mu_n$, $S=A+B$, and $D=A-B$. Independence and
Corollary~\ref{cor:variance} give
$\E D^2=\Var S=2mv_n\le4\nu$.
Set ratios with denominator $S$ to zero on $S=0$. Recall
\eqref{eq:mean-decomposition}:
\[
 f(A,B)=\frac S4-\frac{D^2}{4S}+r,\qquad
 r=\frac{AB}{S(S-1)}\ge0.
\]
On $S\ge\nu$, $\E[D^2/S;S\ge\nu]\le4$. On $S<\nu$,
$D^2/S\le S<\nu$, and Chebyshev's inequality yields
\[
 \E[D^2/S;S<\nu]\le\nu\Pp(S<\nu)
 \le\frac{\Var S}{\nu}\le4.
\]
Together with Lemma~\ref{lem:mean}, this gives
$-2\le b_n:=\mu_{n+1}-q\mu_n\le1/3$.
The convergence of $a_n$ and this bounded increment imply the
absolutely convergent identity
\[
 \lambda q^n-\mu_n=\sum_{r=0}^{\infty}q^{-r-1}b_{n+r}.
\]
Summing the two increment bounds proves \eqref{eq:mean-rate}.
\end{proof}

\begin{corollary}[Fourth centered moment]\label{cor:fourth}
For $Y_n=C_n-\mu_n$,
\begin{equation}\label{eq:fourth-bound}
 \E Y_n^4
 \le6\mu_n v_n+8\mu_n
 \le12\mu_n^2+8\mu_n.
\end{equation}
\end{corollary}

\begin{proof}
Using the size-bias identity,
\begin{align*}
 \E Y_n^4
 &=\E\bigl[C_n(C_n-\mu_n)^3\bigr]
   -\mu_n\E(C_n-\mu_n)^3\\
 &=\mu_n\left[
   \E(C_n^{\mathrm s}-\mu_n)^3
   -\E(C_n-\mu_n)^3\right].
\end{align*}
Since $x\mapsto(x-\mu_n)^3$ is increasing, the domination
$C_n^{\mathrm s}\st C_n+2$ implies
\begin{align*}
 \E Y_n^4
 &\le\mu_n\E\bigl[(Y_n+2)^3-Y_n^3\bigr]\\
 &=\mu_n(6\E Y_n^2+12\E Y_n+8)\\
 &=\mu_n(6v_n+8).
\end{align*}
Finally apply \eqref{eq:variance-bound}.
\end{proof}

Since $\mu_n=O(q^n)$ for $q=2^{d-2}$, these bounds give
\begin{equation}\label{eq:moment-orders}
 v_n=O(q^n),\qquad
 \E(C_n-\mu_n)^4=O(q^{2n}).
\end{equation}
These second- and fourth-moment bounds will control the
fluctuations of the pools in the variance calculation of
Section~\ref{sec:variance}.

\subsection{Exponential bounds}

\begin{proposition}[Global a priori exponential bounds]\label{prop:global-cgf}
For every $n\ge0$ and every $s\in\mathbb R$,
\begin{equation}\label{eq:cgf-global}
 a_n s\le F_n(s)\le a_n g(s),\qquad
        g(s)=\frac{e^{2s}-1}{2}.
\end{equation}
Equivalently, the unscaled logarithmic generating function satisfies
\[
 \mu_n s\le\log\E e^{sC_n}\le\mu_n g(s).
\]
For $0\le z\le1$, these bounds also give
\begin{equation}\label{eq:pgf-negative-field}
 G_n(z)\le
 \exp\left[-\frac{\mu_n}{2}(1-z^2)\right].
\end{equation}
In particular,
\begin{equation}\label{eq:zero-atom-bound}
 \Pp(C_n=0)\le e^{-\mu_n/2}.
\end{equation}
\end{proposition}

\begin{proof}
To obtain the exponential upper bound, we follow the main
idea of Arratia and Baxendale~\cite[Proposition~4.1]{AB2015}.
Jensen's inequality gives $\log\E e^{sC_n}\ge s\mu_n$, proving
the lower bound for every real $s$. For the upper bound, we use
Theorem~\ref{thm:sizebias}, which states that
$C_n^{\mathrm s}\st C_n+2$ at every generation.
Since $C_n$ has bounded support, differentiation and the size-bias
identity \eqref{eq:size-biased-test} give
\begin{equation}\label{eq:cgf-derivative}
 F_n'(s)
 =a_n\frac{\E e^{sC_n^{\mathrm s}}}
              {\E e^{sC_n}}.
\end{equation}

For $s>0$, $x\mapsto e^{sx}$ is increasing, so Theorem~\ref{thm:sizebias}
implies
\begin{equation}\label{eq:positive-mgf-ratio}
 \E e^{sC_n^{\mathrm s}}
 \le e^{2s}\E e^{sC_n},
 \qquad F_n'(s)\le a_n e^{2s}.
\end{equation}

Using $F_n(0)=0$ and integrating from zero to $s$ yields
$F_n(s)\le a_n(e^{2s}-1)/2$.

For $s<0$, the exponential is decreasing. The same stochastic
domination gives the reversed expectation inequality,
\begin{equation}\label{eq:negative-mgf-ratio}
 \E e^{sC_n^{\mathrm s}}
 \ge e^{2s}\E e^{sC_n},
 \qquad
 F_n'(s)\ge a_n e^{2s}.
\end{equation}
Integrating from $s$ to zero gives
\begin{equation}\label{eq:negative-cgf-upper}
 F_n(s)=-\int_s^0F_n'(t)\,dt
 \le-a_n\int_s^0e^{2t}\,dt
 =\frac{a_n}{2}(e^{2s}-1).
\end{equation}
At $s=0$ both bounds are equalities. Multiplication by $q^n$ gives
the unscaled form. For $0<z\le1$, substitute $s=\log z$ in the upper
bound and exponentiate to obtain \eqref{eq:pgf-negative-field}.
Continuity of the polynomial $G_n$ extends it to $z=0$, where
$G_n(0)=\Pp(C_n=0)$, proving \eqref{eq:zero-atom-bound}.
\end{proof}

\section{Matching estimates by conditioning on endpoint colors}
\label{sec:matching}

At a single interface the totals $a,b$ on the two sides are fixed.
If instead each endpoint independently chooses its side, each pair
crosses with probability $1/2$, independently of the other pairs.
We first recover the uniform-matching kernel \eqref{eq:kernel} by
conditioning this experiment on the left total. We then estimate how
much the conditioning can change the generating function. Throughout
this section $z=e^s$ for a finite counting field, and $z=0$ corresponds
to $s=-\infty$.

\subsection{Conditional generating function}

Fix even $a,b\ge0$, and put
\[
 N=\frac{a+b}{2},\qquad \Delta=\frac{a-b}{2},\qquad r(z)=\frac{1+z}{2}.
\]
Take $N$ fixed pairs of distinguishable slots. Give each slot a left or
right color by an independent fair coin toss. Conditional on exactly
$a$ left slots, their positions are uniform over the subsets of size
$a$. The same distribution results from assigning the $a$ labeled left
endpoints and $b$ labeled right endpoints to the slots in a uniformly
random order. Reading off the pairs in this order gives a uniform
matching: each matching is represented by $2^N N!$
permutations, corresponding to the orientations and ordering of its
pairs. Thus the number of mixed pairs, under the condition on the left
total, has generating function $H_{a,b}$.

For one pair let $\xi$ be its number of left endpoints minus one.
The two monochromatic configurations give $\xi=\pm1$, and the two
mixed configurations give $\xi=0$. Before conditioning, the
generating function of the mixed-pair indicator is $r(z)$.
Multiplying the probability of a mixed configuration by $z$ and
normalizing by $r(z)$ gives a probability law $\Pp_z$ with
\begin{equation}\label{eq:walklaw}
 \Pp_z(\xi=-1)=\Pp_z(\xi=1)=\frac1{2(1+z)},\qquad
 \Pp_z(\xi=0)=\frac z{1+z}.
\end{equation}
We use $\Pp_z$ also for the product law of $N$ independent copies
and write $S_N=\xi_1+\cdots+\xi_N$. At $z=1$ this is the original
fair coloring.

\begin{lemma}[Conditioning on the left total]\label{lem:color}
For all even $a,b\ge0$ and all $z\ge0$,
\begin{equation}\label{eq:color}
 \displaystyle
 H_{a,b}(z)=r(z)^N
 \frac{\Pp_z(S_N=\Delta)}{\Pp_1(S_N=\Delta)}.
\end{equation}
\end{lemma}
\begin{proof}
Let $M=\sum_{i=1}^N\mathbf1_{\{\xi_i=0\}}$ be the number of
mixed pairs. The left total is $N+S_N$, so the conditioning event
is $S_N=a-N=\Delta$. By independence of the original pairs, weighting by
$z^M$ changes the law of each increment as in \eqref{eq:walklaw}
and contributes one factor $r(z)$ per pair. Hence
\[
 \E_1\!\left[z^M\mathbf1_{\{S_N=\Delta\}}\right]
 =r(z)^N\Pp_z(S_N=\Delta).
\]
Division by the positive probability $\Pp_1(S_N=\Delta)$ proves the
identity. At $z=0$ use $0^0=1$. The increments then take values
$\pm1$, and $\Delta$ lies in the support since $|\Delta|\le N$ and
$N-\Delta=b$ is even. For $N=0$, take $S_0=M=0$.
\end{proof}

The first factor in \eqref{eq:color} is the independent Bernoulli
generating function. Since $2T(s)=\log r(e^s)$, it can also be
written as
\[
 r(e^s)^N=e^{(a+b)T(s)},\qquad
 T(-\infty)=-\tfrac12\log2.
\]
The remaining factor measures the cost of prescribing the color totals.

\subsection{Lower bound from equal pools}

\begin{lemma}[Contribution from the diagonal]\label{lem:diagonal}
For every even $a\ge0$ and every $z\ge0$,
\begin{equation}\label{eq:diagonal}
 H_{a,a}(z)\ge\frac{r(z)^a}{a+1}.
\end{equation}
If $A,B$ are independent with the same law $p$, supported on
$\{0,2,\ldots,L\}$ for an even $L$, then
\begin{equation}\label{eq:lower-general}
 \E H_{A,B}(z)\ge
 \frac{\bigl(\E r(z)^{A/2}\bigr)^2}{(L/2+1)^2}.
\end{equation}
\end{lemma}
\begin{proof}
For $a=b$, we have $\Delta=0$ and $N=a$. Split the walk into two
independent walks of length $a/2$. The increment law is symmetric
for every $z$, and the first walk takes at most $a+1$ values.
By Cauchy--Schwarz,
\[
 \Pp_z(S_a=0)=\sum_k\Pp_z(S_{a/2}=k)^2\ge\frac1{a+1}.
\]
Since the denominator in \eqref{eq:color} is at most one,
this proves \eqref{eq:diagonal}.

In the expectation over $A,B$, retain just the events $A=B=a$.
Independence gives each such event weight $p(a)^2$. Applying
Cauchy--Schwarz once more, with the weights $a+1$, gives
\begin{align*}
 \E H_{A,B}(z)
 &\ge\sum_{a=0,2,\ldots,L}\frac{p(a)^2 r(z)^a}{a+1}\\
 &\ge\frac{\bigl(\sum_a p(a)r(z)^{a/2}\bigr)^2}
             {\sum_{a=0,2,\ldots,L}(a+1)}
 =\frac{\bigl(\E r(z)^{A/2}\bigr)^2}{(L/2+1)^2}.
\end{align*}
\end{proof}

In the passage from generation $n-1$ to $n$, the bound on either
pool is $L=A_n$. Independence of the $m$ children in a pool gives
\[
 \E r(e^s)^{A/2}=\E e^{T(s)A}=G_{n-1}(e^{T(s)})^m.
\]
Insert this identity in \eqref{eq:lower-general}, take logarithms,
and divide by $q^n$. Since $2m/q=4$, for $n\ge1$ we obtain
\begin{equation}\label{eq:lower-scalar}
 \displaystyle
 F_n(s)\ge4F_{n-1}(T(s))-\frac{2\log(A_n/2+1)}{q^n},
 \qquad -\infty\le s<\infty.
\end{equation}
\subsection{Upper bounds for unequal pools}

For $-1\le v\le1$, let
\begin{equation}\label{eq:entropy}
 \KL(v)=\frac{1+v}{2}\log(1+v)
       +\frac{1-v}{2}\log(1-v),\qquad 0\log0=0.
\end{equation}
This is the relative entropy of a sign with mean $v$ with respect
to a fair sign. Its variational form is
$\KL(v)=\sup_{h\in\mathbb R}\{hv-\log\cosh h\}$, as follows
by solving $\tanh h=v$ for $|v|<1$ and taking limits at $v=\pm1$.

\begin{lemma}[Uniform matching upper bounds]\label{lem:kernelupper}
For $N>0$ put $v=\Delta/N=(a-b)/(a+b)$. For every $z\ge0$,
\begin{equation}\label{eq:kernelupper}
 \displaystyle
 H_{a,b}(z)\le (2N+1)r(z)^N e^{N\KL(v)}.
\end{equation}
For $z\ge1$ one has the stronger estimate
\begin{equation}\label{eq:kernelpositive}
 H_{a,b}(z)\le(2N+1)r(z)^N.
\end{equation}
Both bounds hold for $N=0$ on setting $N\KL(v)=0$.
\end{lemma}
\begin{proof}
For the numerator in \eqref{eq:color}, \eqref{eq:walklaw} gives
\[
 \E_z e^{h\xi}=\frac{z+\cosh h}{1+z}\le\cosh h .
\]
By the exponential Markov inequality, for each $h\in\mathbb R$,
$\Pp_z(S_N=\Delta)$ is at most
$e^{-h\Delta}(\E_z e^{h\xi})^N$. Optimizing over $h$ therefore gives
\begin{equation}\label{eq:numerator}
 \Pp_z(S_N=\Delta)\le e^{-N\KL(v)}.
\end{equation}

For the denominator, $N+S_N$ under $\Pp_1$ is the number of left
endpoints in $2N$ independent fair tosses. Set $p=(N+\Delta)/(2N)$.
The integer $N+\Delta$ is a mode for
$\operatorname{Bin}(2N,p)$, so its mass is at least $1/(2N+1)$.
Changing the success parameter to $1/2$ multiplies this particular
mass by
\[
 (2p)^{-(N+\Delta)}\,[2(1-p)]^{-(N-\Delta)}
 = e^{-2N\KL(v)}.
\]
For $p=0,1$ the same equality follows directly from the mass of the
all-right or all-left configuration. Consequently,
\begin{equation}\label{eq:denominator}
 \Pp_1(S_N=\Delta)=4^{-N}\binom{2N}{N+\Delta}
 \ge\frac{e^{-2N\KL(v)}}{2N+1}.
\end{equation}
Combining \eqref{eq:numerator}
and \eqref{eq:denominator} in \eqref{eq:color} gives
\eqref{eq:kernelupper}.

When $z\ge1$, the increment generating function is smaller:
\[
 \E_z e^{h\xi}=1+\frac{\cosh h-1}{1+z}
 \le\frac{1+\cosh h}{2}=\cosh^2(h/2).
\]
The substitution $h=2u$ gives
$\sup_h\{hv-2\log\cosh(h/2)\}=2\KL(v)$. The numerator is thus
at most $e^{-2N\KL(v)}$, exactly the exponential factor in
\eqref{eq:denominator}. This proves \eqref{eq:kernelpositive}.
\end{proof}

Near balance, $\KL(v)=v^2/2+O(v^4)$. In terms of the two totals,
\begin{equation}\label{eq:quadratic-imbalance}
 N\KL(v)=\frac{(a-b)^2}{4(a+b)}
 +O\!\left(\frac{(a-b)^4}{(a+b)^3}\right)
 \qquad\left(\frac{|a-b|}{a+b}\to0\right).
\end{equation}
The bound \eqref{eq:kernelupper} also applies when one pool is empty.

For $s\ge0$, average \eqref{eq:kernelpositive}, use
$A+B\le2A_n$, and use independence of the two pools. This gives
\[
 G_n(e^s)\le(2A_n+1)G_{n-1}(e^{T(s)})^{2m}.
\]
With $E_n(s)=F_n(s)-4F_{n-1}(T(s))$ as in \eqref{eq:intro-map},
this estimate and \eqref{eq:lower-scalar} prove
\begin{equation}\label{eq:positive-scalar}
 -\frac{2\log(A_n/2+1)}{q^n}
 \le E_n(s)\le\frac{\log(2A_n+1)}{q^n},\qquad s\ge0.
\end{equation}
Since $A_n=A_0m^n$, the error is $O((n+1)q^{-n})$, uniformly
over the whole positive half-line.

\subsection{Probability bounds for unequal pools}

It remains to control the factor $e^{N\KL(v)}$ under the input law
when $s<0$. Independence gives $\Pp(A=a,B=b)=\Pp(A=a)\Pp(B=b)$,
so bounds on the probabilities of the two pool sizes can be combined. We will show that an upper bound on the
generating function of a single pool forces an additional cost for
unequal pools with given sum $2N$.

We use upper bounds $K$ with $K''\le2K'$, starting from the
exponential bound in Proposition~\ref{prop:global-cgf}. This condition
ensures that $K^*$ is sufficiently convex to compensate for the factor
$e^{N\KL(v)}$ when the pool sizes differ. We specify the conditions
on $K$ needed for this comparison, including at an empty pool.

\begin{definition}
A function $K\colon\mathbb R\to\mathbb R$ is admissible if it is
twice continuously differentiable, $K(0)=0$, $K(-\infty)$ is finite,
$K'$ maps $\mathbb R$ onto $(0,\infty)$, and
\begin{equation}\label{eq:curvature}
 0<K''(h)\le2K'(h)\qquad(h\in\mathbb R).
\end{equation}
For $x\ge0$ write
$I(x)=K^*(x)=\sup_{h\in\mathbb R}\{hx-K(h)\}$.
\end{definition}

\begin{lemma}[Cost of unequal inputs]\label{lem:entropyconvexity}
If $K$ is admissible, $x,y\ge0$, $u=(x+y)/2>0$ and
$v=(x-y)/(x+y)$, then
\begin{equation}\label{eq:entropyconvexity}
 I(x)+I(y)-2I(u)\ge u\KL(v).
\end{equation}
\end{lemma}
\begin{proof}
For $x>0$, there is a unique $h_x$ with $K'(h_x)=x$.
Duality gives $I'(x)=h_x$ and hence
\[
 I''(x)=\frac1{K''(h_x)}\ge\frac1{2K'(h_x)}=\frac1{2x}.
\]
Thus $I(x)-\tfrac12(x\log x-x)$ is convex on $(0,\infty)$.
Applying its midpoint inequality and using $x=u(1+v)$ and
$y=u(1-v)$, we obtain
\begin{align*}
 I(x)+I(y)-2I(u)
 &\ge\tfrac12\bigl[x\log x+y\log y-2u\log u\bigr]
 =u\KL(v).
\end{align*}

For the extension to the axes we verify continuity at zero.
Since $K$ is increasing, $I(0)=-K(-\infty)$. For $h<0$,
monotonicity of $K'$ gives
\[
 0\le\tfrac{|h|}{2}K'(h)\le K(h/2)-K(h)\longrightarrow0
 \qquad(h\to-\infty).
\]
It follows from $I(K'(h))=hK'(h)-K(h)$ and $K'(h)\to0$ that
$I(x)\to I(0)$ as $x\downarrow0$. This proves the endpoint
assertion as well.
\end{proof}

\subsection{Iteration of upper bounds}

\begin{proposition}[Propagation of an admissible upper bound]\label{prop:envelope}
Let $A,B$ be independent with the same law on $\{0,2,\ldots,L\}$,
where $L$ is even, and suppose that for an admissible $K$ and a
constant $\beta$,
\begin{equation}\label{eq:pool-envelope}
 \log\E e^{hA}\le K(h)+\beta\qquad(h\in\mathbb R).
\end{equation}
Put $\kappa(L)=2\log(L/2+1)+\log(2L+1)$. Then, for every
$-\infty\le s<\infty$,
\begin{equation}\label{eq:envelope-propagate}
 \log\E H_{A,B}(e^s)\le2K(T(s))+2\beta+\kappa(L).
\end{equation}
\end{proposition}
\begin{proof}
Write $p(a)=\Pp(A=a)$ and $I=K^*$. The inequality
$p(a)e^{ha}\le\E e^{hA}$ holds for every $h$. Taking the best
choice of $h$ in \eqref{eq:pool-envelope} gives
$p(a)\le e^{\beta-I(a)}$. Now fix the values $a,b$ and assume
first that $a+b>0$. Set $N=(a+b)/2$ and $v=(a-b)/(a+b)$.
By Lemma~\ref{lem:kernelupper}, Lemma~\ref{lem:entropyconvexity}
and the inequality $NT(s)-I(N)\le K(T(s))$ defining the convex
conjugate, we obtain
\begin{align*}
 p(a)p(b)H_{a,b}(e^s)
 &\le(2N+1)
  \exp\{2\beta-I(a)-I(b)+2NT(s)+N\KL(v)\}\\
 &\le(2N+1)\exp\{2\beta-2I(N)+2NT(s)\}\\
 &\le(2L+1)\exp\{2\beta+2K(T(s))\}.
\end{align*}
If $a=b=0$, the kernel equals one and
the same bound follows from $p(0)\le e^{\beta-I(0)}$ and
$-I(0)\le K(T(s))$. In particular the argument applies also
at $s=-\infty$, since $T(-\infty)$ is finite. Summing over
at most $(L/2+1)^2$ ordered pairs $(a,b)$ gives
\eqref{eq:envelope-propagate}.
\end{proof}

The next proposition makes this bound iterable by preserving its
admissible part and tracking the additive error separately.

\begin{proposition}[Iteration of admissible upper bounds]
\label{prop:iterable-envelope}
If $K$ is admissible and $c>0$, then $cK$ and $cK\circ T$ are
admissible. In particular, let $r\ge1$, let $U$ be admissible, and
suppose that
\[
 \log M_{r-1}(h)\le U(h)+\beta\qquad(h\in\mathbb R).
\]
Then, for every $-\infty\le s<\infty$,
\begin{equation}\label{eq:unscaled-step}
 \log M_r(s)\le2mU(T(s))+2m\beta+\kappa(A_r),
\end{equation}
and the new upper function $2mU\circ T$ is admissible.
\end{proposition}
\begin{proof}
Positive scaling preserves all the admissibility conditions.
For $\widehat K=cK\circ T$, the chain rule gives
\begin{align}
 \frac{\widehat K''(s)}{\widehat K'(s)}
 &=\frac{K''(T(s))}{K'(T(s))}T'(s)+\frac{T''(s)}{T'(s)}
 \notag\\
 &\le2T'(s)+\frac{T''(s)}{T'(s)}=1,\label{eq:invariant}
\end{align}
because $2T'(s)=e^s/(1+e^s)$ and
$T''(s)/T'(s)=1/(1+e^s)$. Both derivatives of $\widehat K$
are positive. At $-\infty$, $T$ has a finite limit and $T'\to0$,
so $\widehat K$ has a finite limit and $\widehat K'\to0$.
At $+\infty$, $T(s)\to\infty$ and $T'(s)\to1/2$, whence
$\widehat K'(s)\to\infty$. Since $T(0)=0$, we also have
$\widehat K(0)=0$. Thus $\widehat K$ is admissible.

For the hierarchical application, independence of the $m$ children gives the pool
bound \eqref{eq:pool-envelope} with $K=mU$ and offset $m\beta$.
Each pool is bounded by $A_r$. Proposition~\ref{prop:envelope}
therefore gives \eqref{eq:unscaled-step}. The closure just proved
shows that $2mU\circ T$ is admissible. Keeping the additive constant
separate ensures that the upper function used at the next step
still vanishes at zero.
\end{proof}

The initial function $g$ in Proposition~\ref{prop:global-cgf} is
admissible, with $g''=2g'$. Hence
Proposition~\ref{prop:iterable-envelope} can be iterated starting
from $U=\mu_k g$ and $\beta=0$ at any earlier generation $k$.

\section{Scalar recursion, SCGF convergence and large deviations}\label{sec:scgf}

We iterate the matching estimates to obtain the two-sided bounds
\eqref{eq:windows} from an earlier generation. These bounds yield both
the approximate scalar recursion \eqref{eq:intro-map} and quantitative
convergence \eqref{eq:quantitative-scgf}. We then derive the
large-deviation principle.

\subsection{Bounds from an earlier generation}

For $n\ge1$ and $0\le j\le n$, set
\begin{equation}\label{eq:errors}
 \varepsilon_n=q^{-n}\kappa(A_n),\qquad
 B_{n,j}=\sum_{r=0}^{j-1}4^r\varepsilon_{n-r},\qquad B_{n,0}=0.
\end{equation}
We also set $B_{0,0}=0$. Here $\kappa(A_n)$ is the logarithmic cost in \eqref{eq:unscaled-step}.
Since $A_n=A_0m^n$, the cost $\kappa(A_n)$ grows at most linearly in $n$. With
\begin{equation}\label{eq:quantitative-scale}
 h_n=(n+1)q^{-n},\qquad
 \alpha=\frac{\log4}{\log(16q)}=\frac{2}{d+2},\qquad \rho_n=h_n^\alpha,
\end{equation}
the inequality $h_{n-r}\le q^rh_n$ gives
\begin{equation}\label{eq:error-bound}
 \varepsilon_n\le C h_n,\qquad
 B_{n,j}\le C h_n\sum_{r=0}^{j-1}(4q)^r\le C h_n(4q)^j .
\end{equation}
Throughout this section the constants
in bounds that are uniform over the field depend only on $d$ and $A_0$.

\begin{proposition}[Bounds at fixed depth]\label{prop:windows}
Let $1\le j\le n$, $k=n-j$, and $s_0=s$, $s_r=\Tin{r}(s)$. For every
real field $s$ and at $s=-\infty$,
\begin{equation}\label{eq:windows}
 a_k4^j s_j-B_{n,j}\ \le\ F_n(s)\ \le\ a_k4^j g(s_j)+B_{n,j}.
\end{equation}
\end{proposition}
\begin{proof}
Lemma~\ref{lem:diagonal} gives the lower bound
\eqref{eq:lower-scalar}, whose error is at most $\varepsilon_n$.
Iterating it $j$ times gives
$F_n(s)\ge4^j F_k(s_j)-B_{n,j}$. The lower bound of
Proposition~\ref{prop:global-cgf} at generation $k$ gives
$F_k(s_j)\ge a_ks_j$. Even for $s=-\infty$, the field at which
this last inequality is used is finite, since $T(-\infty)=-(\log2)/2$.

For the upper estimate, start at the same generation $k$ with
$\log M_k(s)\le\mu_k g(s)$, the upper bound of
Proposition~\ref{prop:global-cgf}. After
$\ell$ steps the function that bounds the unscaled logarithm, apart
from its additive error, is
\[
 U_{k+\ell}(s)=\mu_k(2m)^\ell g(\Tin{\ell}(s)),\qquad 0\le\ell\le j.
\]
Proposition~\ref{prop:iterable-envelope} takes each member
of this family to the next while preserving admissibility. If
$b_\ell$ denotes the additive error, the same proposition gives
\[
 b_0=0,\qquad b_{\ell+1}=2m b_\ell+\kappa(A_{k+\ell+1}),\qquad
 b_j=\sum_{r=0}^{j-1}(2m)^r \kappa(A_{n-r}).
\]
Using $2m=4q$, we obtain $q^{-n}b_j=B_{n,j}$ and
$q^{-n}U_{k+j}(s)=4^ja_k g(s_j)$. This proves the upper bound,
including the endpoint covered by
Proposition~\ref{prop:iterable-envelope}.
\end{proof}

\subsection{Scalar recursion at all fields}\label{sec:negative}

\begin{proposition}[Uniform scalar recursion]\label{prop:all-field-recursion}
For every $n\ge1$ and $-\infty\le s<\infty$,
\[
 F_n(s)=4F_{n-1}(T(s))+E_n(s).
\]
There is a constant $C$, depending only on $d,A_0$, such that
\begin{equation}\label{eq:positive-one-step-error}
 \sup_{s\ge0}|E_n(s)|\le C h_n
\end{equation}
and
\[
 -C h_n\le E_n(s)\le C\rho_n,
 \qquad -\infty\le s\le0.
\]
Consequently $\sup_{s\in\mathbb R\cup\{-\infty\}}|E_n(s)|\to0$.
\end{proposition}
\begin{proof}
For $s\ge0$, Lemmas~\ref{lem:diagonal} and~\ref{lem:kernelupper}
give \eqref{eq:positive-scalar}, which proves
\eqref{eq:positive-one-step-error}. For $s\le0$, the lower estimate
also follows from Lemma~\ref{lem:diagonal}, through
\eqref{eq:lower-scalar}.

To bound the negative-field remainder from above, we compare both
terms at the same earlier generation. Fix $1\le j\le n$, put
$k=n-j$, and write $s_r=\Tin{r}(s)$. The two estimates will have
the same coefficient $a_k$; we first bound the width between their
leading terms.

Put $y=1-e^s\in[0,1]$, with $e^{-\infty}=0$.
Since $T(s)=\frac12\log(1-y/2)$ and the derivative of
$y\mapsto-\log(1-y/2)$ is $1/(2-y)\le1$ on $[0,1]$,
$|s_1|\le y/2$. Also $s_1\in[-(\log2)/2,0]$, $T(0)=0$, and
$0<T'(s)\le1/4$ on the negative half-line. It follows that
\begin{equation}\label{eq:contraction}
 |s_j|\le\tfrac12(1-e^s)4^{-(j-1)},\qquad 1\le j\le n .
\end{equation}
Now $g(0)=0$, $g'(0)=1$ and $g''$ is bounded on $[-(\log2)/2,0]$.
Taylor's theorem and the boundedness of $(a_k)$ from
Lemma~\ref{lem:mean} give
\begin{equation}\label{eq:window-width}
 0\le a_k4^j\bigl[g(s_j)-s_j\bigr]
 \le C(1-e^s)^2 4^{-j},\qquad -\infty\le s\le0 .
\end{equation}

Apply Proposition~\ref{prop:windows} to $F_n(s)$ with depth $j$,
and to $F_{n-1}(T(s))$ with depth $j-1$. For $j=1$, use
Proposition~\ref{prop:global-cgf} for the second pair of bounds.
After multiplication of that pair by four, the two intervals have
the same leading endpoints
\[
 L=a_k4^js_j,\qquad H=a_k4^jg(s_j).
\]
More precisely, $F_n(s)$ belongs to
$[L-B_{n,j},H+B_{n,j}]$, while $4F_{n-1}(T(s))$ belongs to
$[L-4B_{n-1,j-1},H+4B_{n-1,j-1}]$. The latter error is
$4B_{n-1,j-1}=B_{n,j}-\varepsilon_n$, also at $j=1$ by the empty-sum
convention. Thus \eqref{eq:error-bound} and \eqref{eq:window-width}
give
\begin{equation}\label{eq:negative-error}
 |E_n(s)|\le H-L+2B_{n,j}
 \le C\bigl[(1-e^s)^2 4^{-j}+h_n(4q)^j\bigr].
\end{equation}
Take, for all sufficiently large $n$,
\begin{equation}\label{eq:depth}
 j_n=\left\lfloor\frac{\log(1/h_n)}{\log(16q)}\right\rfloor .
\end{equation}
Then $1\le j_n\le n$, $4^{-j_n}\le4\rho_n$ and
$h_n(4q)^{j_n}\le\rho_n$. For the remaining finitely many
generations \eqref{eq:negative-error} with $j=1$ gives a finite
uniform bound. Together with \eqref{eq:positive-one-step-error},
this proves all the assertions.
\end{proof}

\begin{remark*}[Increasing iteration depth]
For $1\le j\le n$, successive substitution gives
\begin{equation}\label{eq:common-iteration}
 F_n(s)=4^j F_{n-j}(s_j)+R_{n,j}(s),\qquad
 R_{n,j}(s)=\sum_{r=0}^{j-1}4^rE_{n-r}(s_r).
\end{equation}
For fixed $j$, Proposition~\ref{prop:all-field-recursion} makes this
sum tend uniformly to zero. When $j$ grows with $n$, the factors
$4^r$ amplify earlier errors, so one-step convergence alone does
not control the sum. For $s\ge0$, \eqref{eq:positive-one-step-error}
gives
\begin{equation}\label{eq:positive-remainder-bound}
 |R_{n,j}(s)|\le C h_n\sum_{r=0}^{j-1}(4q)^r .
\end{equation}
For $s\le0$, Propositions~\ref{prop:windows} and~\ref{prop:global-cgf}
bound the difference in \eqref{eq:common-iteration} by
$a_{n-j}4^j[g(s_j)-s_j]+B_{n,j}$. Hence
\eqref{eq:error-bound} and \eqref{eq:window-width} give
\begin{equation}\label{eq:negative-net-error}
 |R_{n,j}(s)|\le C\bigl[(1-e^s)^2 4^{-j}+h_n(4q)^j\bigr].
\end{equation}
The convergence proof below uses the bounds of
Proposition~\ref{prop:windows} directly.
\end{remark*}

\subsection{Quantitative convergence of the SCGF}\label{sec:positive}

\begin{theorem}[Uniform quantitative convergence]\label{thm:quantitative-scgf}
Let $\lambda>0$ be the mean limit of Lemmas~\ref{lem:mean}
and~\ref{lem:positive}, and let $f_*$ be given by
\eqref{eq:intro-main}, with $f_*(-\infty)=-\pi^2/8$.
For each fixed $R\ge0$ there is a constant $C_R$ such that
\begin{equation}\label{eq:quantitative-scgf}
 \sup_{-\infty\le s\le R}|F_n(s)-\lambda f_*(s)|
 \le C_R\rho_n,\qquad n\ge1 .
\end{equation}
Thus $F_n\to\lambda f_*$ uniformly on every such interval, including
\[
 \lim_{n\to\infty}q^{-n}\log\Pp(C_n=0)=-\frac{\lambda\pi^2}{8}.
\]
The constant for the entire negative half-line depends only on $d,A_0$.
\end{theorem}
\begin{proof}
Fix $R\ge0$, $1\le j\le n$, and write $k=n-j$ and
$s_j=\Tin{j}(s)$. We estimate the two leading terms in
\eqref{eq:windows} using the explicit expressions for $s_j$.
For $s\ge0$ put $u=\arcosh(e^s)$. Iterating the coordinate identity
\eqref{eq:rg-hyperbolic-coordinate} from
Subsection~\ref{sec:strategy} gives
\[
 s_j=\log\cosh(u/2^j),\qquad
 g(s_j)=\tfrac12\sinh^2(u/2^j).
\]
Taylor's theorem gives, uniformly for $s\in[0,R]$,
\begin{equation}\label{eq:positive-fixed-depth-bounds}
 4^js_j=u^2/2+O_R(4^{-j}),\qquad
 4^jg(s_j)=u^2/2+O_R(4^{-j}).
\end{equation}

For $-\infty\le s\le0$ put $\theta=\arccos(e^s)\in[0,\pi/2]$.
The coordinate identity \eqref{eq:rg-real-coordinate}, extended
to the endpoint by continuity, similarly gives
\[
 s_j=\log\cos(\theta/2^j),\qquad
 g(s_j)=-\tfrac12\sin^2(\theta/2^j).
\]
Since $j\ge1$, the arguments belong to $[0,\pi/4]$ even when
$s=-\infty$. Taylor's theorem on this interval gives
\begin{equation}\label{eq:negative-scalar-iterates}
 4^js_j=-\theta^2/2+O(\theta^4 4^{-j}),\qquad
 4^jg(s_j)=-\theta^2/2+O(\theta^4 4^{-j}).
\end{equation}
The two branch estimates show that both leading terms in
\eqref{eq:windows} differ from $a_k f_*(s)$ by at most $C_R4^{-j}$,
uniformly for $-\infty\le s\le R$.
On this interval $f_*$ is bounded. Lemma~\ref{lem:mean-rate} gives
$|a_k-\lambda|\le Cq^{-k}$; combining this with
\eqref{eq:error-bound} yields
\begin{equation}\label{eq:depth-error}
 \sup_{-\infty\le s\le R}|F_n(s)-\lambda f_*(s)|
 \le C_R\bigl[4^{-j}+q^{-(n-j)}+h_n(4q)^j\bigr].
\end{equation}
Choose $j=j_n$ as in \eqref{eq:depth}, in the proof of
Proposition~\ref{prop:all-field-recursion}. The first and third terms
are $O(\rho_n)$. For the middle term, $q^{j_n}\le
h_n^{-\log q/\log(16q)}$ and $q^{-n}=h_n/(n+1)$ give
\[
 q^{-(n-j_n)}
 \le\frac{h_n^{2\alpha}}{n+1},\qquad
 1-\frac{\log q}{\log(16q)}=2\alpha .
\]
This proves \eqref{eq:quantitative-scgf} for all sufficiently large
$n$. Taking $j=1$ in \eqref{eq:depth-error} covers the remaining
generations after increasing $C_R$. The bound implies the asserted
uniform convergence. At $s=-\infty$, $G_n(0)=\Pp(C_n=0)$ and
$f_*(-\infty)=-\pi^2/8$, giving the zero-crossing rate.
\end{proof}

In dimension $d=3$, $q=2$ and $\alpha=2/5$. In particular the error
in the scaled logarithm of the zero-crossing probability is
$O(((n+1)2^{-n})^{2/5})$.

\subsection{Large deviations and strong convexity}\label{sec:ldp}

\begin{theorem}\label{thm:ldp}
The laws of $X_n=C_n/q^n$ satisfy a large-deviation principle at speed
$q^n$, with good rate function
\begin{equation}\label{eq:rate}
 I_\lambda(x)=
 \begin{cases}
 +\infty,&x<0,\\
 \lambda\pi^2/8,&x=0,\\
 x\log\cos\theta+\lambda\theta^2/2,
       &0<x<\lambda,\quad x/\lambda=\theta\cot\theta,\quad0<\theta<\pi/2,\\
 0,&x=\lambda,\\
 x\log\cosh u-\lambda u^2/2,
       &x>\lambda,\quad x/\lambda=u\cothh u,\quad u>0.
 \end{cases}
\end{equation}
It is the Legendre transform of $\Lambda(s)=\lambda f_*(s)$.
For $x>0$ it is smooth and
\begin{equation}\label{eq:strong-convexity}
 I_\lambda'(x)=s_x,\qquad
 I_\lambda''(x)=\frac1{\lambda f_*''(s_x)}>\frac1\lambda,
 \qquad \Lambda'(s_x)=x.
\end{equation}
Its continuous extension at zero is strongly convex on $[0,\infty)$,
with sharp modulus $1/\lambda$.
\end{theorem}
\begin{proof}
The two expressions for $f_*$ form one real analytic function.
Indeed, $y\mapsto\log\cosh\sqrt{2y}$ is defined near zero by
its power series and has derivative one there; its analytic inverse
is $f_*$ near zero. For $s>0$ set $u=\arcosh e^s$; for $s<0$ set
$\theta=\arccos e^s$. Direct differentiation gives
\[
 f_*'(s)=
 \begin{cases}
 u\cothh u,&s>0,\\
 1,&s=0,\\
 \theta\cot\theta,&s<0.
 \end{cases}
\]
The second derivatives are
\begin{align*}
 f_*''(s)
 &=\frac{\cosh u(\sinh u\cosh u-u)}{\sinh^3u}
   =1-\frac{u\cosh u-\sinh u}{\sinh^3u},&&s>0,\\
 f_*''(s)
 &=\frac{\cos\theta(\theta-\sin\theta\cos\theta)}{\sin^3\theta}
   =1-\frac{\sin\theta-\theta\cos\theta}{\sin^3\theta},&&s<0.
\end{align*}
Each first expression is positive and each subtracted numerator in the
second expression is positive. At zero, $f_*''(0)=2/3$.
Thus $0<f_*''(s)<1$ everywhere, and $f_*'$ increases from zero to infinity.
The unique optimizer for every $x>0$ gives \eqref{eq:rate}.
For $x=0$ the supremum is attained as $s\to-\infty$; for $x<0$ it is
infinite.

We now apply the G\"artner--Ellis theorem
\cite[Theorem~2.3.6(c) and the following remark on general speeds]{DZ1998}.
The speed $q^n$ tends to infinity, and Theorem~\ref{thm:quantitative-scgf}
gives, for every $s\in\mathbb R$,
\[
 \lim_{n\to\infty}\frac1{q^n}\log\E e^{q^nsX_n}
 =\lim_{n\to\infty}F_n(s)=\Lambda(s)=\lambda f_*(s).
\]
Its effective domain $\{s:\Lambda(s)<\infty\}$ is all of $\mathbb R$,
so zero belongs to its interior. The function $\Lambda$ is convex,
continuous, and differentiable everywhere, as verified above. It is
therefore lower semicontinuous and essentially smooth: differentiability
holds throughout the interior of its domain, and the steepness condition
at finite boundary points is vacuous because that domain has no boundary.
All the hypotheses of the theorem are satisfied. Thus, for every Borel
set $B\subset\mathbb R$,
\begin{equation}\label{eq:ldp-bounds}
 \begin{split}
 -\inf_{x\in B^\circ}I_\lambda(x)
 &\le\liminf_{n\to\infty}q^{-n}\log\Pp(X_n\in B)\\
 &\le\limsup_{n\to\infty}q^{-n}\log\Pp(X_n\in B)
 \le-\inf_{x\in\overline B}I_\lambda(x),
 \end{split}
\end{equation}
with good rate function $I_\lambda=\Lambda^*$, computed in
\eqref{eq:rate}.
Exponential tightness can also be checked directly: since $X_n\ge0$,
for any $s>0$ and $M>0$,
\[
 \limsup_{n\to\infty}q^{-n}\log\Pp(X_n\notin[0,M])
 \le\Lambda(s)-sM\longrightarrow-\infty\qquad(M\to\infty).
\]

For completeness, the standard tilting argument makes the lower bound
explicit. For $x>0$, define the tilted law
$\Pp_{n,s_x}$ by density $\exp(s_xC_n-q^nF_n(s_x))$.
Theorem~\ref{thm:quantitative-scgf} gives, for every real $h$,
\[
 \lim_{n\to\infty}q^{-n}
 \log\E_{n,s_x}e^{hq^n(X_n-x)}
 =\Lambda(s_x+h)-\Lambda(s_x)-hx.
\]
Since $\Lambda'(s_x)=x$, the right-hand side is $o(|h|)$ as
$h\to0$. For each $\varepsilon>0$, Chernoff bounds with a
sufficiently small positive and negative $h$ therefore give
\[
 \limsup_{n\to\infty}q^{-n}
 \log\Pp_{n,s_x}(|X_n-x|\ge\varepsilon)<0.
\]
Changing measure on $|X_n-x|<\varepsilon$ now gives
\[
 \liminf_{n\to\infty}q^{-n}
 \log\Pp(|X_n-x|<\varepsilon)
 \ge-I_\lambda(x)-|s_x|\varepsilon.
\]
Letting $\varepsilon\downarrow0$ proves the local lower bound at $x>0$.
At zero, any neighborhood contains the event $C_n=0$, and
Theorem~\ref{thm:quantitative-scgf} gives
\[
 \lim_{n\to\infty}q^{-n}\log\Pp(C_n=0)
 =-\lambda\pi^2/8=-I_\lambda(0).
\]
This also verifies the endpoint lower bound directly.

The inverse-function formula gives \eqref{eq:strong-convexity}.
Consequently $I_\lambda(x)-x^2/(2\lambda)$ is convex on $(0,\infty)$ and
extends continuously and convexly to zero. Finally
$f_*''(s)\to1$ as $s\to\infty$, proving sharpness of the modulus.
\end{proof}

By direct computation from \eqref{eq:rate}, the rate has its unique
minimum at $\lambda$, with
\[
 I_\lambda''(\lambda)=\frac3{2\lambda},\qquad
 I_\lambda(x)=\frac{3(x-\lambda)^2}{4\lambda}
              +O((x-\lambda)^3).
\]
At the left endpoint it is continuous but has an infinite negative
right slope:
\[
 I_\lambda(x)=\frac{\lambda\pi^2}{8}
 +x\left[\log\frac{2x}{\pi\lambda}-1\right]
 +\frac{2x^2}{\pi^2\lambda}+O(x^3/\lambda^2),\qquad x\downarrow0.
\]
At the other extreme, the same parametric formula gives
\[
 I_\lambda(x)=\frac{x^2}{2\lambda}-x\log2
 +(1+o(1))\,x e^{-2x/\lambda},\qquad x\to\infty.
\]

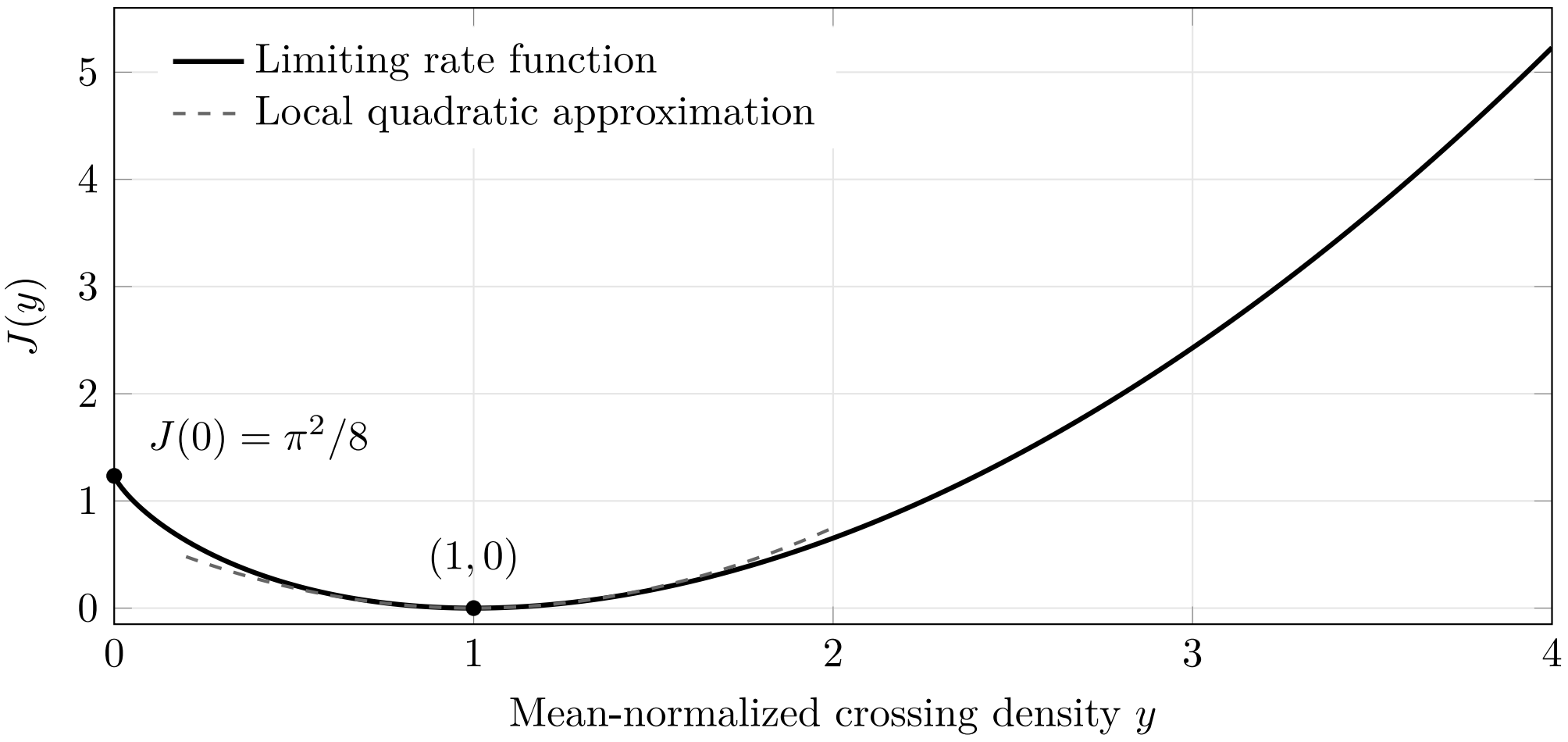
\begin{figure}[tbp]
\centering
\begin{tikzpicture}
\begin{axis}[
 width=0.86\linewidth,height=6.8cm,
 xmin=0,xmax=4,ymin=-0.15,ymax=5.6,
 xlabel={Mean-normalized crossing density $y$},ylabel={$J(y)$},
 xtick={0,1,2,3,4},ytick={0,1,2,3,4,5},
 grid=major,grid style={black!10},
 tick label style={font=\small},label style={font=\small},
 legend style={at={(0.03,0.97)},anchor=north west,
   draw=none,fill=white,font=\small},
 legend cell align=left]
% Parametric Legendre transform from the rate formula, with endpoints set exactly.
\addplot[black,very thick,no marks] coordinates {
 (0,1.23370055014)
 (0.0001,1.23263435985)
 (0.0004,1.22999033107)
 (0.0009,1.22608248564)
 (0.0016,1.22107813399)
 (0.0025,1.21509419875)
 (0.0036,1.20822092216)
 (0.0049,1.20053191368)
 (0.0064,1.19208939823)
 (0.0081,1.18294731448)
 (0.01,1.17315330005)
 (0.0121,1.16275004122)
 (0.0144,1.15177623283)
 (0.0169,1.14026728553)
 (0.0196,1.12825586212)
 (0.0225,1.11577229391)
 (0.0256,1.10284491057)
 (0.0289,1.08950030586)
 (0.0324,1.0757635549)
 (0.0361,1.06165839408)
 (0.04,1.04720737171)
 (0.0441,1.03243197557)
 (0.0484,1.01735274167)
 (0.0529,1.00198934789)
 (0.0576,0.986360695172)
 (0.0625,0.970484978323)
 (0.0676,0.954379748191)
 (0.0729,0.938061966566)
 (0.0784,0.921548054882)
 (0.0841,0.904853937648)
 (0.09,0.887995081341)
 (0.0961,0.870986529384)
 (0.1024,0.853842933716)
 (0.1089,0.836578583401)
 (0.1156,0.81920743063)
 (0.1225,0.801743114441)
 (0.1296,0.784198982413)
 (0.1369,0.766588110572)
 (0.1444,0.7489233217)
 (0.1521,0.731217202224)
 (0.16,0.713482117834)
 (0.1681,0.695730227951)
 (0.1764,0.677973499176)
 (0.1849,0.660223717803)
 (0.1936,0.642492501501)
 (0.2025,0.624791310226)
 (0.2116,0.607131456451)
 (0.2209,0.589524114761)
 (0.2304,0.571980330876)
 (0.2401,0.55451103015)
 (0.25,0.537127025593)
 (0.2601,0.519839025445)
 (0.2704,0.502657640359)
 (0.2809,0.485593390198)
 (0.2916,0.468656710506)
 (0.3025,0.451857958649)
 (0.3136,0.435207419674)
 (0.3249,0.418715311896)
 (0.3364,0.402391792242)
 (0.3481,0.386246961352)
 (0.36,0.370290868478)
 (0.3721,0.354533516182)
 (0.3844,0.338984864848)
 (0.3969,0.323654837021)
 (0.4096,0.308553321592)
 (0.4225,0.293690177831)
 (0.4356,0.279075239286)
 (0.4489,0.264718317545)
 (0.4624,0.250629205888)
 (0.4761,0.236817682819)
 (0.49,0.2232935155)
 (0.5041,0.210066463079)
 (0.5184,0.197146279937)
 (0.5329,0.18454271884)
 (0.5476,0.172265534016)
 (0.5625,0.160324484157)
 (0.5776,0.14872933535)
 (0.5929,0.137489863941)
 (0.6084,0.126615859342)
 (0.6241,0.116117126774)
 (0.64,0.106003489962)
 (0.6561,0.0962847937768)
 (0.6724,0.0869709068271)
 (0.6889,0.0780717240108)
 (0.7056,0.0695971690217)
 (0.7225,0.061557196818)
 (0.7396,0.0539617960531)
 (0.7569,0.0468209914718)
 (0.7744,0.0401448462734)
 (0.7921,0.0339434644438)
 (0.81,0.0282269930587)
 (0.8281,0.0230056245583)
 (0.8464,0.0182895989969)
 (0.8649,0.0140892062665)
 (0.8836,0.0104147882981)
 (0.9025,0.0072767412391)
 (0.9216,0.00468551761088)
 (0.9409,0.00265162844462)
 (0.9604,0.00118564539828)
 (0.9801,0.000298202854434)
 (1,0)
 (1.03,0.000671016498168)
 (1.06,0.00266864558551)
 (1.09,0.00597085367457)
 (1.12,0.0105569733268)
 (1.15,0.0164075932912)
 (1.18,0.023504459974)
 (1.21,0.031830388885)
 (1.24,0.0413691848224)
 (1.27,0.0521055697383)
 (1.3,0.0640251173782)
 (1.33,0.0771141939098)
 (1.36,0.0913599038684)
 (1.39,0.10675004083)
 (1.42,0.123273042302)
 (1.45,0.140917948388)
 (1.48,0.159674363834)
 (1.51,0.179532423115)
 (1.54,0.200482758256)
 (1.57,0.222516469134)
 (1.6,0.245625096002)
 (1.63,0.269800594053)
 (1.66,0.295035309816)
 (1.69,0.321321959229)
 (1.72,0.348653607243)
 (1.75,0.377023648814)
 (1.78,0.40642579117)
 (1.81,0.436854037255)
 (1.84,0.468302670239)
 (1.87,0.500766239008)
 (1.9,0.534239544579)
 (1.93,0.568717627329)
 (1.96,0.604195755018)
 (1.99,0.640669411508)
 (2.02,0.678134286158)
 (2.05,0.716586263818)
 (2.08,0.756021415405)
 (2.11,0.796435988999)
 (2.14,0.837826401431)
 (2.17,0.880189230336)
 (2.2,0.923521206629)
 (2.23,0.967819207375)
 (2.26,1.01308024905)
 (2.29,1.05930148112)
 (2.32,1.10648017998)
 (2.35,1.15461374321)
 (2.38,1.20369968402)
 (2.41,1.25373562615)
 (2.44,1.30471929882)
 (2.47,1.35664853206)
 (2.5,1.40952125223)
 (2.53,1.46333547773)
 (2.56,1.51808931493)
 (2.59,1.57378095428)
 (2.62,1.63040866664)
 (2.65,1.6879707997)
 (2.68,1.74646577464)
 (2.71,1.80589208291)
 (2.74,1.86624828317)
 (2.77,1.9275329983)
 (2.8,1.98974491266)
 (2.83,2.0528827694)
 (2.86,2.11694536783)
 (2.89,2.18193156109)
 (2.92,2.24784025369)
 (2.95,2.31467039934)
 (2.98,2.38242099879)
 (3.01,2.45109109779)
 (3.04,2.5206797851)
 (3.07,2.59118619062)
 (3.1,2.66260948365)
 (3.13,2.73494887107)
 (3.16,2.8082035958)
 (3.19,2.88237293512)
 (3.22,2.95745619927)
 (3.25,3.03345272991)
 (3.28,3.11036189881)
 (3.31,3.18818310646)
 (3.34,3.26691578088)
 (3.37,3.34655937633)
 (3.4,3.42711337221)
 (3.43,3.50857727191)
 (3.46,3.59095060177)
 (3.49,3.67423291003)
 (3.52,3.75842376589)
 (3.55,3.84352275854)
 (3.58,3.92952949632)
 (3.61,4.01644360579)
 (3.64,4.10426473099)
 (3.67,4.19299253258)
 (3.7,4.28262668715)
 (3.73,4.37316688648)
 (3.76,4.46461283685)
 (3.79,4.55696425837)
 (3.82,4.6502208844)
 (3.85,4.74438246088)
 (3.88,4.83944874582)
 (3.91,4.93541950871)
 (3.94,5.03229452999)
 (3.97,5.13007360059)
 (4,5.2287565214)
};
\addlegendentry{Limiting rate function}
\addplot[black!60,dashed,thick,domain=0.2:2,samples=61]
 {3*(x-1)^2/4};
\addlegendentry{Local quadratic approximation}
\addplot[only marks,mark=*,mark size=1.7pt,black,forget plot]
 coordinates {(0,1.233700550136)(1,0)};
\node[anchor=south west,font=\small] at (axis cs:0.05,1.233700550136)
 {$J(0)=\pi^2/8$};
\node[anchor=south,font=\small] at (axis cs:1,0.12) {$(1,0)$};
\end{axis}
\end{tikzpicture}
\caption{Universal large-deviation rate $J(y)$, computed from the exact
parametric formulas in \eqref{eq:rate}. Its endpoint is
$J(0)=\pi^2/8$ and its unique minimum is $J(1)=0$.
The dashed curve is the local Gaussian approximation
$3(y-1)^2/4$, consistent with $J''(1)=3/2$.
The rate in the original normalization is
$I_\lambda(x)=\lambda J(x/\lambda)$.}
\label{fig:limiting-rate}
\end{figure}

The mean-normalized rate function
$J(y)=I_\lambda(\lambda y)/\lambda$ is shown in
Figure~\ref{fig:limiting-rate}. It describes the large deviations of
$C_n/\mu_n$ at speed $\mu_n$.

\begin{corollary}[Approximation of the convex conjugate]
\label{cor:quantitative-conjugate}
Define the finite-generation convex conjugate
\[
 I_n(x)=\sup_{s\in\mathbb R}\{sx-F_n(s)\}.
\]
For every finite $M>0$, there are $C_M<\infty$ and $n_M$ such that
\begin{equation}\label{eq:quantitative-conjugate}
 \sup_{0\le x\le M}|I_n(x)-I_\lambda(x)|
 \le C_M\rho_n,\qquad n\ge n_M.
\end{equation}
In particular, the estimate holds at $x=0$, where
$I_n(0)=-q^{-n}\log\Pp(C_n=0)$.
\end{corollary}
\begin{proof}
Since $\Lambda'(s)\to\infty$ as $s\to\infty$, choose $R>1$ with
$\Lambda(R)-\Lambda(R-1)>M$. For sufficiently large $n$,
Theorem~\ref{thm:quantitative-scgf} implies
$F_n(R)-F_n(R-1)>M$. Convexity then gives, for $s>R$,
\[
 F_n(s)\ge F_n(R)+(s-R)[F_n(R)-F_n(R-1)].
\]
Consequently $sx-F_n(s)\le Rx-F_n(R)$ whenever $0\le x\le M$.
The same argument applies to $\Lambda$. Both suprema defining the
conjugates may therefore be restricted to $s\le R$, and
\[
 |I_n(x)-I_\lambda(x)|
 \le\sup_{s\le R}|F_n(s)-\Lambda(s)|\le C_R\rho_n.
\]
This bound is uniform in $x\in[0,M]$. At zero, monotone convergence
of $G_n(e^s)$ to $\Pp(C_n=0)$ as $s\to-\infty$ gives the stated
identity.
\end{proof}

\begin{remark}
The conjugate $I_n$ supplies finite-generation Chernoff bounds.
Estimate \eqref{eq:quantitative-conjugate} controls this deterministic
function; a corresponding estimate for local probabilities would
require an additional argument.
\end{remark}

\section{Variance asymptotics and the first correction to the mean}\label{sec:variance}

Lefevere and Tasaki decompose the output variance exactly as
$\E w(A,B)+\Var f(A,B)$ and evaluate the two terms under their
Gaussian closure~\cite[Eqs.~(8)--(9) and Supplemental Material,
Eqs.~(SM.14)--(SM.17)]{LT20C}. We use the variance and fourth-moment
bounds from Section~\ref{sec:sizebias} to control the error in each
term. In particular, the fourth moment controls the event that the
total pool size is small, where the denominator in the conditional
mean prevents a uniform expansion about the mean pool size.

\begin{proposition}\label{prop:variance-law}
For every $d\ge3$ and positive even $A_0$, one has $v_n/\mu_n\to2/3$.
\end{proposition}
\begin{proof}

We will show that the variance-to-mean ratios satisfy the contracting
recursion
\begin{equation}\label{eq:variance-ratio-recursion}
 \frac{v_{n+1}}{\mu_{n+1}}
 =\frac12+\frac14\frac{v_n}{\mu_n}+o(1).
\end{equation}

At generation $n$, put $\mu=\mu_n$, $v=v_n$, and
$\nu=m\mu=\E A=\E B$, $\sigma^2=mv$.
Lemma~\ref{lem:positive} gives $\lambda>0$, hence
$\nu\to\infty$. Lemma~\ref{lem:sums} transfers the domination of
Theorem~\ref{thm:sizebias} to the pools. Applying the moment arguments
of Corollaries~\ref{cor:variance} and~\ref{cor:fourth} to each pool
then gives second and fourth central moments of orders $O(\nu)$
and $O(\nu^2)$.
For $S=A+B$, $D=A-B$, this implies
\[
 \Var S=2\sigma^2=O(\nu),\qquad
 \E(S-2\nu)^4=O(\nu^2),\qquad \E D^4=O(\nu^2).
\]
Set all terms with denominator $S$ to zero at $S=0$. Then
\[
 f(A,B)=S/4+R,\qquad
 R=-\frac{D^2}{4S}+r,\qquad
 r=\frac{AB}{S(S-1)},\quad 0\le r\le1/3.
\]
The bound on $r$ uses the evenness of $A,B$, as in the proof of
Lemma~\ref{lem:mean}.
The term $S/4$ has variance $\sigma^2/8$, so it remains
to control the remainder in $L^2$. We split at $S=\nu$ to bound
the denominator on one event and use the fourth moment to control
the probability of the other.
On $S\ge\nu$, $\E[D^4/S^2;S\ge\nu]=O(1)$.
On $S<\nu$, use $D^4/S^2\le S^2\le\nu^2$ and
$\Pp(S<\nu)=O(\nu^{-2})$. Hence $\E R^2=O(1)$ and
\begin{equation}\label{eq:propagated-variance}
 \Var f(A,B)=\sigma^2/8+O(\sqrt\nu),\qquad
 \mu_{n+1}=q\mu_n+O(1).
\end{equation}
Also $A/\nu,B/\nu\to1$ in probability, so
$w(A,B)/\nu\to1/4$ in probability.
The exact formula \eqref{eq:conditional} gives
$w(a,b)\le(2/3)f(a,b)\le(a+b)/6+2/9$.
Since $\E[(S/\nu)^2]=4+2\sigma^2/\nu^2=4+O(\nu^{-1})$,
this bound gives uniform integrability of $w(A,B)/\nu$. Hence
\[
 \E w(A,B)=\nu/4+o(\nu).
\]
Total variance and \eqref{eq:propagated-variance} now yield
\[
 v_{n+1}=\frac{q}{2}\mu_n+\frac{q}{4}v_n+o(\mu_n).
\]
Dividing by $\mu_{n+1}=q\mu_n+O(1)$ gives
\eqref{eq:variance-ratio-recursion}. Corollary~\ref{cor:variance}
bounds the ratios by two, and the contracting recursion proves
their convergence to $2/3$.
\end{proof}

\begin{proposition}\label{prop:correction}
For every $d\ge3$ and positive even $A_0$,
\begin{equation}\label{eq:mean-correction}
 \mu_n=\lambda q^n-\frac1{12(q-1)}+o(1).
\end{equation}
\end{proposition}
\begin{proof}
Use the notation of Proposition~\ref{prop:variance-law}.
On $S\ge\nu$, Cauchy--Schwarz gives
\[
 \E\left[\left|\frac{D^2}{S}-\frac{D^2}{2\nu}\right|;
                   S\ge\nu\right]
 \le\frac{(\E D^4)^{1/2}(\Var S)^{1/2}}{2\nu^2}
 =O(\nu^{-1/2}).
\]
On $S<\nu$, both terms are bounded by a constant times $\nu$, and the
event has probability $O(\nu^{-2})$. Therefore
$\E(D^2/S)=v_n/\mu_n+o(1)$.
Moreover, $r=AB/[S(S-1)]\to1/4$ in probability and is bounded.
We therefore obtain the same two contributions to the mean increment
as in the formal $d=2$ expansion of
\cite[Supplemental Material, Eq.~(SM.19)]{LT20C}. Here $q>1$, and
the estimates above control the remainder. Proposition~\ref{prop:variance-law}
now gives
\[
 \delta_n:=\mu_{n+1}-q\mu_n
 =\frac14-\frac{v_n}{4\mu_n}+o(1)\longrightarrow\frac1{12}.
\]
Lemma~\ref{lem:mean-rate} bounds $\mu_k-\lambda q^k$
uniformly, hence also the increments $\delta_k$. Summing the
recurrence and applying dominated convergence with the summable
weights $q^{-j-1}$ gives
\[
 \lambda q^n-\mu_n
 =\sum_{j=0}^{\infty}q^{-j-1}\delta_{n+j}
 \longrightarrow\frac1{12(q-1)},
\]
proving \eqref{eq:mean-correction}.
\end{proof}
\section*{AI use statement} 
We have used OpenAI's chatGPT in the preparation of this work for brainstorming, assistance with proofs and searching the existing literature. 

\section*{Acknowledgments}
IM is supported by Toyota Konpon Research Institute, Inc.,
JST CREST (JPMJCR25Q2) and JSPS Grant-in-Aid for Transformative
Research Areas (A) (25H01365).
We have benefited from discussions with Hal Tasaki throughout the preparation of this work.

\end{document}